\documentclass[11pt]{article}

\usepackage[a4paper,margin=1in]{geometry}
\usepackage{amsmath,amssymb,amsthm,mathtools}
\usepackage{bm}
\usepackage{graphicx}
\usepackage{booktabs}
\usepackage[caption=false]{subfig}
\usepackage[hidelinks]{hyperref}
\usepackage[capitalize,nameinlink]{cleveref}

\numberwithin{equation}{section}
\allowdisplaybreaks[2]
\theoremstyle{plain}
\newtheorem{theorem}{Theorem}[section]
\newtheorem{lemma}[theorem]{Lemma}
\newtheorem{corollary}[theorem]{Corollary}
\newtheorem{proposition}[theorem]{Proposition}
\newtheorem{assumption}[theorem]{Assumption}
\crefname{assumption}{Assumption}{Assumptions}

\theoremstyle{remark}
\newtheorem{remark}[theorem]{Remark}

\title{Barrier-Balanced Schemes for Invariant-Domain
	Stochastic Differential Equations}

\author{
	Yongyuan Qiao\thanks{ School of Mathematics, Southeast University,
		Nanjing 211189, China (\href{mailto:Qiaoyongyuan@seu.edu.cn}{Qiaoyongyuan@seu.edu.cn}).}
	\and
	Wanrong Cao\thanks{
		School of Mathematics, Southeast University,
		Nanjing 211189, China
		(\href{mailto:wrcao@seu.edu.cn}{wrcao@seu.edu.cn}).
		Corresponding author.}
}

\date{}

\hypersetup{
  pdftitle={Barrier-Balanced Schemes for Invariant-Domain Stochastic Differential Equations}
}

\begin{document}
\maketitle
\begin{abstract}
We propose a class of barrier-balanced schemes for stochastic differential
equations evolving in an invariant domain. The main idea is to introduce a
monotone singular barrier function into the discretization in a balanced form, so that
its resolvent yields a unique numerical value strictly inside the
domain at every time step. This leads to the barrier-balanced Euler (BBE)
scheme and a multidimensional barrier-balanced Milstein (BBM) extension,
which apply to equations with regular as well as boundary-singular drift. We prove maximal strong convergence of order
\(1/2\) for BBE and order \(1\) for BBM, and verify the assumptions for
several models. Beyond these assumptions, BBE remains domain-preserving for the
CIR and Wright--Fisher equations, with mean-square error
\(O(1/\lvert\log h\rvert)\). Numerical experiments on scalar equations, the unit ball, and the simplex illustrate the strict domain preservation and the convergence orders; they also compare accuracy and cost with drift-implicit Euler on a coupled logarithmic-potential system and show that, for a singular drift, the numerical barrier coefficient can be chosen to reduce the bias of stationary statistics.
\end{abstract}

\noindent\textbf{Key words. }
stochastic differential equations, invariant domain, 
resolvent, domain-preserving schemes, Milstein scheme, strong convergence
\par

\smallskip
\noindent\textbf{MSC codes. }
65C30, 60H35, 60H10
\par

\section{Introduction}

Stochastic differential equations whose solutions remain in a bounded
invariant domain arise in population dynamics, phase-field models, and
polymer dynamics. Examples include the Wright--Fisher and SIS models
\cite{DangerfieldEtAl2012,ChenGanWang2021}, Allen--Cahn-type equations
\cite{Ulander2024}, and the finitely extensible nonlinear elastic (FENE)
model for polymeric fluids \cite{JourdainLelievreLeBris2004}. In this article,
we consider
\[
	dX(t)=F(X(t))\,dt+G(X(t))\,dW(t),
	\qquad X(0)=x_0\in D,
\]
where \(D\subset\mathbb R^d\) is a bounded open convex domain,
\(F:D\to\mathbb R^d\) and \(G:D\to\mathbb R^{d\times d_W}\) are locally
Lipschitz in \(D\), and \(W\) is a \(d_W\)-dimensional Brownian motion. We
are interested in equations whose exact solution remains in \(D\) (the
precise conditions are given in Section~\ref{sec:exact}) and in numerical
schemes that preserve this property.

Three features make this requirement delicate. First, the drift may be
singular on \(\partial D\), as in the logarithmic-potential model, whose
drift contains \(-\theta\operatorname{arctanh}x\). Such a drift cannot be
evaluated on \(\partial D\), so a numerical value in
\(\overline D\setminus D\) leaves the next step undefined; the numerical
solution has to stay in the open domain \(D\), not only in
\(\overline D\). Second, in models with regular coefficients, such as the
SIS equation, the diffusion vanishes at the boundary and no inward singular
drift is available; an explicit step does not inherit this degeneracy, and
the Euler--Maruyama scheme can leave \(D\) (see
Table~\ref{tab:preservation}); the constraint then has to be enforced by the
scheme itself. Third, in several dimensions, the geometry of \(D\) matters: componentwise
transformations and splittings designed for hypercubes do not apply directly
to non-product domains such as the unit ball, where the noise may also be
state-dependent and noncommutative.

A variety of positivity- and boundary-preserving methods have been
developed for stochastic differential equations, including balanced and
implicit schemes
\cite{MilsteinPlatenSchurz1998,KahlSchurz2006,HighamMaoSzpruch2013,
	Alfonsi2013} and methods that use the structure of the coefficients of
the Wright--Fisher model and of non-colliding particle systems
\cite{DangerfieldEtAl2012,NgoTaguchi2020}. In one dimension, the
Lamperti transform is particularly effective and has led to first- and
higher-order boundary-preserving schemes
\cite{NeuenkirchSzpruch2014,Ulander2024,LiuNeuenkirchWang2025,Ulander2026}.
It is, however, determined by the diffusion coefficient and requires the
transformed equation to have sufficient regularity, and in several
dimensions the reduction of a general diffusion matrix to unit diffusion
requires compatibility conditions; see, for example, \cite{AitSahalia2008}.
Logarithmic transformations \cite{ChenGanWang2021,YangHuang2021} also
preserve the domain, but the transformed equation may have coefficients
with stronger growth. Semianalytic, splitting, and flow-based methods
\cite{MoroSchurz2007,KellyLord2023,Ulander2024,ErdoganLord2026} rely on a
decomposition into subproblems whose flows preserve the state space or can
be solved sufficiently accurately; the recent methods in
\cite{ErdoganLord2026,BrehierCohen2026} are domain-preserving for
multidimensional SDEs on hypercubes. Projection \cite{Pettersson2000}
enforces general convex constraints but naturally returns values in the
closed domain, which is the first difficulty above; see the experiment of
Section~\ref{subsec:high-dimensional-experiment}. Despite the
	similar name, the artificial barriers of Ulander~\cite{UlanderArtificial2024}
	are of a different nature: for scalar SDEs, the coefficients are modified and
	an auxiliary reflected SDE is introduced on a smaller interval inside the
	original domain, whose boundary-preserving discretizations yield
	approximations that remain in the original domain. In these works, the preservation property usually depends
on a particular transformation, splitting structure, domain geometry, or
singular structure of the original equation; a structural comparison is
given in Table~\ref{tab:method-comparison}.

We use instead a monotone singular barrier and its resolvent. We associate
\(D\) with a sufficiently smooth monotone barrier \(A:D\to\mathbb R^d\)
whose growth keeps bounded sublevel sets of \(|A|\) away from
\(\partial D\), and set \(Q_\gamma=I+\gamma A\) for \(\gamma>0\). Under the
monotonicity and boundary conditions of Section~\ref{sec:exact},
\(Q_\gamma\) is a bijection from \(D\) onto \(\mathbb R^d\), so the
resolvent \(Q_\gamma^{-1}=(I+\gamma A)^{-1}\) maps every point of
\(\mathbb R^d\) into \(D\), and a step of the form
\(X_{n+1}=Q_\gamma^{-1}(Z_n)\) lies in \(D\) for every
\(Z_n\in\mathbb R^d\). 

Monotone resolvents also appear in the analysis of
equations with singular nonlinearities: for the stochastic Allen--Cahn
equation with logarithmic potential, Bertacco \cite{Bertacco2021} replaces
the singular monotone part of the nonlinearity by its Yosida approximation,
which is defined through the resolvent, and proves well-posedness by
passing to the limit in the regularization parameter. Here, the resolvent
itself is used in the time discretization. Proximal maps and mirror maps also play
		important roles in Langevin algorithms for nonsmooth or constrained
		sampling~\cite{Pereyra2016,Ehrhardt2024,Hsieh2018,Ahn2021,Li2022}. When
		\(A=\nabla\Phi\) and \(\theta=0\), the BBE step~\eqref{eq:intro-bbe} below
		can be written as an Euler-type update in the dual coordinates of the
		step-dependent mirror map \(\nabla(\frac12|x|^2+\kappa h^{1/2}\Phi)\). These
		sampling methods are designed to approximate a target distribution, whereas
		we study maximal strong convergence for prescribed SDEs with general drift
		and diffusion coefficients. The same function \(A\) also
serves at the continuous level: \(|A(X(t))|\) becomes large when \(X(t)\)
approaches \(\partial D\), and a Lyapunov estimate for \(A(X(t))\) shows
that the exact solution does not reach the boundary. The barrier is
chosen from the geometry of \(D\) and the estimates required by the
equation; it need not be a Lamperti transform and is not determined by
\(G\), which allows state-dependent non-commutative diffusion matrices and
non-product domains such as the unit ball.

If the drift contains a singular term \(-\theta A\), we write
\(F=f-\theta A\), where \(\theta>0\) is fixed by the equation; for a
regular drift, we take \(\theta=0\) and \(f=F\), and the barrier is used
only in the numerical scheme. Treating \(f\) and \(G\) explicitly and
\(-\theta A\) implicitly, adding the balancing term
\(-\kappa h^{1/2}(A(X_{n+1})-A(X_n))\) with a numerical barrier coefficient
\(\kappa\ge0\), we obtain the
barrier-balanced Euler (BBE) scheme
\begin{equation}\label{eq:intro-bbe}
	Q_{\gamma_h}(X_{n+1})
	=X_n+\kappa h^{1/2}A(X_n)+hf(X_n)+G(X_n)\Delta W_n,
	\qquad
	\gamma_h=\theta h+\kappa h^{1/2},
\end{equation}
where \(\theta+\kappa>0\), \(\Delta W_n=W(t_{n+1})-W(t_n)\), and
\(t_n=nh\). The multidimensional barrier-balanced Milstein (BBM) scheme
reads
\begin{equation}\label{eq:intro-bbm}
	Q_{\gamma_h}(X_{n+1})
	=X_n+\kappa h A(X_n)+hf(X_n)
	+G(X_n)\Delta W_n+\mathcal M_n(X_n),
\end{equation}
where \(\gamma_h=(\theta+\kappa)h\) and \(\mathcal M_n\) denotes the
standard multidimensional Milstein correction, defined in
Section~\ref{sec:schemes}. Both
\eqref{eq:intro-bbe} and \eqref{eq:intro-bbm} are of the form \(X_{n+1}=Q_{\gamma_h}^{-1}(Z_n)\), so every step has a
unique value in \(D\). When \(\theta>0\), we may take \(\kappa=0\), while
\(\kappa>0\) is required when \(\theta=0\). For \(\theta>0\), the
coefficient \(\kappa\) remains a free parameter; for BBM it amounts to a
different decomposition of \(F\), and
Section~\ref{subsec:scalar-experiments} shows how it can be chosen from a
linearization of the drift.

Our main results are the following.
\begin{itemize}
\item[(i)] Based on a Lyapunov estimate for \(A(X(t))\), we give a sufficient
condition for the exact solution to remain in \(D\), and we prove the
moment bounds and temporal regularity estimates needed for the numerical
analysis (Theorem~\ref{thm:exact} and Lemma~\ref{lem:barrier-regularity}).

\item[(ii)] For regular and boundary-singular drifts, the BBE scheme has a
unique value strictly inside \(D\) at every step and for every step
size. Under suitable moment and regularity assumptions, it has maximal
strong order \(1/2\) (Theorems~\ref{thm:strict-preservation}
	and~\ref{thm:strong-convergence}).

\item[(iii)] The BBM scheme retains strict domain preservation in several
dimensions, including non-product domains such as the unit ball, and has
maximal strong order one under additional regularity assumptions
(Corollary~\ref{cor:milstein-preservation} and
	Theorem~\ref{thm:milstein-convergence}). For general noise, it uses the
full iterated It\^o integrals; under commutative noise, these reduce to
products of Brownian increments.

\item[(iv)] For the CIR and Wright--Fisher equations, whose square-root
diffusion coefficients are not covered by our main convergence
assumptions, the BBE scheme remains strictly inside the state space at
every step, and
\(\mathbb E\max_{0\le n\le N}|X(t_n)-X_n|^2\le C/\log(1/h)\) for small
\(h\), for all positive parameters and without requiring that the
exact solution avoid the boundary
(Proposition~\ref{prop:square-root-convergence}).

\end{itemize}

The assumptions are verified for scalar models, an equation on the unit
	ball with noncommutative noise, a simplex-valued SDE, and a coupled
	logarithmic-potential system. On these examples, the numerical experiments
	compare BBE and BBM with the explicit Euler--Maruyama and Milstein schemes
	and with drift-implicit Euler, and illustrate the choice of \(\kappa\) for a
	singular drift.  Section~\ref{sec:exact} treats the
exact solution, Section~\ref{sec:schemes} introduces the BBE and BBM
schemes and proves their strict domain preservation,
Section~\ref{sec:convergence} establishes their strong convergence,
Section~\ref{sec:numerics} presents the numerical experiments, and
Section~\ref{sec:conclusion} lists open questions. Appendices~\ref{app:coupled-proof}
and~\ref{app:square-root-proof} contain the proofs of
Propositions~\ref{prop:coupled-log-moments}
and~\ref{prop:square-root-convergence}.

\section{Invariant-domain and exact-solution estimates}\label{sec:exact}
\vspace{-2pt}
In this section, we introduce the barrier function $A$ associated with the
domain $D$ and give conditions under which the exact solution remains in
$D$.  We then derive the moment bounds and temporal regularity estimates
needed later in the strong convergence analysis.

Let \(D\subset\mathbb R^d\) be a bounded open convex domain and let \(T>0\).
On a filtered probability space
\((\Omega,\mathcal F,(\mathcal F_t)_{t\ge0},\mathbb P)\), consider
\begin{equation}\label{eq:sde}
 dX(t)=F(X(t))\,dt+G(X(t))\,dW(t),
 \qquad X(0)=x_0\in D,
\end{equation}
where \(W\) is a \(d_W\)-dimensional Brownian motion,
\(F:D\to\mathbb R^d\), \(G:D\to\mathbb R^{d\times d_W}\), and
\(x_0\) is deterministic.  For vectors, \(|\cdot|\) and
\(\langle\cdot,\cdot\rangle\) denote the Euclidean norm and inner product;
for matrices, \(|\cdot|\) denotes the Frobenius norm.  For a vector- or
matrix-valued random variable \(Z\), write
\(\|Z\|_{L^p}=(\mathbb E|Z|^p)^{1/p}\).
The letter \(C\) denotes a positive constant which may change from line to
line.

\subsection{Invariant-domain property of the exact solution}

Let \(A\in C^2(D;\mathbb R^d)\) satisfy
\begin{equation}\label{eq:barrier-geometry}
	\begin{aligned}
		\langle x-y,A(x)-A(y)\rangle &\ge 0,
		&& x,y\in D,\\
		\{x\in D:|A(x)|\le R\}
		&\text{ is a compact subset of }D,
		&& R>0.
	\end{aligned}
\end{equation}
These two conditions imply that \(D\) is convex, which is why we assume \(D\) to be
convex throughout.  In the scalar case \(D=(\ell,r)\), these
conditions hold whenever \(A'(x)>0\) for \(x\in D\),
\(\lim_{x\downarrow\ell}A(x)=-\infty\), and
\(\lim_{x\uparrow r}A(x)=+\infty\).
\begin{proposition}\label{prop:barrier-construction}
	Let \(D\subset\mathbb R^d\) be a bounded open convex set.
	If \(\Phi\in C^3(D)\) is convex and \(|\nabla\Phi(x)|\to\infty\) as
	\(x\to\partial D\), then \(A=\nabla\Phi\) satisfies \eqref{eq:barrier-geometry}.
\end{proposition}

\begin{proof}
	The monotonicity follows from the convexity of \(\Phi\).
	For any \(R>0\), the boundary growth of \(|A|\) implies
		that the sublevel set \(K_R=\{x\in D:|A(x)|\le R\}\) stays a positive distance from \(\partial D\), while the
	continuity of \(A\) makes \(K_R\) relatively closed in \(D\).
	As \(D\) is bounded, \(K_R\) is compactly contained in \(D\).
\end{proof}
For equations with and without a singular drift, we write
\begin{equation}\label{eq:drift-decomposition}
	F(x)=f(x)-\theta A(x),\qquad \theta\ge0,
\end{equation}
where \(f=F\) if \(\theta=0\).
If \(\theta>0\), the term \(-\theta A\) is already part of the drift, and the decomposition is not unique: for another barrier
function $\widetilde A$ for $D$, setting $\widetilde f:=f+\theta(\widetilde A-A)$
gives $F=\widetilde f-\theta\widetilde A$; Section~\ref{subsec:scalar-experiments}
illustrates the use of this freedom.
For instance, for the logarithmic-potential equation~\eqref{eq:log-model} below,
\(A(x)=\operatorname{arctanh}x=\frac12\log\frac{1+x}{1-x}\),
\(f(x)=\theta_c x\), and
\(F(x)=\theta_c x-\theta\operatorname{arctanh}x\).
The coefficient \(\theta\) is thus a model parameter, not a
stabilization parameter.  Its numerical use is described in Section~\ref{sec:schemes}.

For \(\phi\in C^2(D;\mathbb R^k)\), we define
\begin{equation}\label{eq:ito-operators}
 \mathcal L_0\phi=D\phi\,F
    +\frac12\sum_{j=1}^{d_W}D^2\phi[G_j,G_j],
 \qquad
 \mathcal L_1\phi=D\phi\,G,
\end{equation}
where \(G_j\) is the \(j\)-th column of \(G\), and
\(D^2\phi[G_j,G_j]\) denotes the second derivative applied to the
pair \((G_j,G_j)\), componentwise.  Here
\(\mathcal L_0\phi:D\to\mathbb R^k\) and
\(\mathcal L_1\phi:D\to\mathbb R^{k\times d_W}\); for \(\phi=A\),
we have \(k=d\).  The operator \(\mathcal L_0\) always uses the full
drift \(F\) in \eqref{eq:sde}.  When \(d=d_W=k=1\), the operators
reduce to
\(\mathcal L_0\phi=F\phi'+\frac12G^2\phi''\) and
\(\mathcal L_1\phi=G\phi'\).  In particular,
\(\mathcal L_0f=Ff'+\frac12G^2f''\) in the scalar case.

\begin{assumption}\label{ass:invariance}
 The functions \(F,G\) are locally Lipschitz on \(D\), and \(A\) satisfies
 \eqref{eq:barrier-geometry}.  There exists
 \(V\in C^2(\mathbb R^d;[1,\infty))\) such that
 \(V(y)\to\infty\) as \(|y|\to\infty\) and, for \(x\in D\),
 \begin{equation}\label{eq:lyap-generator}
 \langle\nabla V(A(x)),\mathcal L_0A(x)\rangle
 +\frac12\operatorname{Tr}\bigl[
 (\mathcal L_1A(x))^{\mathsf T}D^2V(A(x))\mathcal L_1A(x)\bigr]
 \le CV(A(x)).
 \end{equation}
\end{assumption}

\begin{theorem}\label{thm:exact}
 Under Assumption~\ref{ass:invariance}, equation \eqref{eq:sde} has a unique
 continuous strong solution on \([0,T]\) such that
 \begin{equation}\label{eq:exact-preservation}
 \mathbb P\bigl(X(t)\in D\text{ for every }t\in[0,T]\bigr)=1.
 \end{equation}
 Moreover,
 \begin{equation}\label{eq:exact-lyap}
 \sup_{0\le t\le T}\mathbb E V(A(X(t)))
 \le e^{CT}V(A(x_0)).
 \end{equation}
\end{theorem}
\begin{proof}
	For integers \(R>|A(x_0)|\), let \(K_R=\{x\in D:|A(x)|\le R\}\) and
	\(D_R=\{x\in D:|A(x)|<R\}\). By \eqref{eq:barrier-geometry}, \(K_R\) is
	compactly contained in \(D\) and \(D_R\subset K_R\subset D_{R+1}\). We
	extend the restrictions of \(F\) and \(G\) to \(K_R\) to globally Lipschitz
	functions \(F_R\) and \(G_R\) on \(\mathbb R^d\), denote by \(X^R\) the
	global strong solution of the corresponding equation with \(X^R(0)=x_0\),
	and set \(\tau_R=\inf\{t\ge0:X^R(t)\notin D_R\}\). By pathwise uniqueness,
	\(X^{R+1}=X^R\) on \([0,\tau_R]\) and \(\tau_R<\tau_{R+1}\) on
	\(\{\tau_R<\infty\}\). Setting \(\zeta=\lim_{R\to\infty}\tau_R\) and
	\(X=X^R\) on \([0,\tau_R]\), we obtain the unique maximal \(D\)-valued
	strong solution with lifetime \(\zeta\); moreover, \(\tau_R\le\zeta\) and
	\(|A(X(\tau_R))|=R\) on \(\{\tau_R<\infty\}\).

	As the stopped process \(X(t\wedge\tau_R)\) stays in the compact set
	\(K_R\), the stopped stochastic integral in It\^o's formula for
	\(V(A(X(t\wedge\tau_R)))\) has zero mean. Using \eqref{eq:ito-operators}
	and \eqref{eq:lyap-generator}, we obtain
	\[
	\mathbb E V(A(X(t\wedge\tau_R)))
	\le V(A(x_0))+C\int_0^t\mathbb E V(A(X(s\wedge\tau_R)))\,ds ,
	\]
	and by Gronwall's inequality,
	\(\mathbb E V(A(X(t\wedge\tau_R)))\le e^{Ct}V(A(x_0))\) for \(0\le t\le T\),
	uniformly in \(R\). On \(\{\zeta\le T\}\), we have \(\tau_R\le T\) and
	\(|A(X(\tau_R))|=R\), and therefore
	\[
	\mathbb P(\zeta\le T)\le\mathbb P(\tau_R\le T)
	\le\frac{e^{CT}V(A(x_0))}{\inf_{|y|\ge R}V(y)}\longrightarrow0
	\qquad\text{as }R\to\infty .
	\]
	As a result, \(\zeta>T\) almost surely, which proves
	\eqref{eq:exact-preservation}. Finally,
	\(V(A(X(t\wedge\tau_R)))\to V(A(X(t)))\) almost surely, and we obtain
	\eqref{eq:exact-lyap} by Fatou's lemma.
\end{proof}

\subsection{Moment bounds and temporal regularity}

For the convergence analysis, we impose the following additional moment condition.

\begin{assumption}\label{ass:moments}
 Fix \(p\ge2\).  The function \(G\) is bounded on \(D\), and there exists
 a function \(V_p\) satisfying Assumption~\ref{ass:invariance} in place of
 \(V\) such that
 \begin{equation}\label{eq:lyap-domination}
 |A(x)|^p+|F(x)|^p+|\mathcal L_0A(x)|^p+|\mathcal L_1A(x)|^p
 \le C_pV_p(A(x)),\qquad x\in D.
 \end{equation}
\end{assumption}
\begin{remark}\label{rem:sufficient-condition}
		A simple sufficient condition for Assumptions~\ref{ass:invariance}
	and~\ref{ass:moments} is
	\(|\mathcal L_0A(x)|+|\mathcal L_1A(x)|\le C(1+|A(x)|)\), together with bounded \(f\) and \(G\) in the decomposition
	\(F=f-\theta A\). One may then take
	\(V_p(y)=(1+|y|^2)^{p/2}\).
	For equations with regular drift, this condition typically expresses a
	balance between the singular derivatives of \(A\) and the degeneracy of
	\(F\) and \(G\) near the boundary. It is sufficient but not necessary;
	for equations with a singular inward drift, stronger growth of
	\(\mathcal L_0A\) may instead be controlled through dissipativity, as in
	Proposition~\ref{prop:log-moments}.
\end{remark}

\begin{lemma}\label{lem:barrier-regularity}
 Under Assumptions~\ref{ass:invariance} and \ref{ass:moments}, 
 \begin{equation}\label{eq:barrier-moments}
 \sup_{0\le t\le T}\bigl(
 \|A(X(t))\|_{L^p}+\|F(X(t))\|_{L^p}
 +\|\mathcal L_0A(X(t))\|_{L^p}
 +\|\mathcal L_1A(X(t))\|_{L^p}\bigr)\le C.
 \end{equation}
 For \(0\le s\le t\le T\),
 \begin{equation}\label{eq:holder}
 \|X(t)-X(s)\|_{L^p}
 +\|A(X(t))-A(X(s))\|_{L^p}\le C|t-s|^{1/2}.
 \end{equation}
 Furthermore,
 \begin{equation}\label{eq:barrier-ito}
 A(X(t))-A(X(s))
 =\int_s^t\mathcal L_0A(X(u))\,du
  +\int_s^t\mathcal L_1A(X(u))\,dW(u),
 \end{equation}
 where \(\int_0^t\mathcal L_1A(X(u))\,dW(u)\) is a martingale.
\end{lemma}

\begin{proof}
Applying Theorem~\ref{thm:exact} to \(V_p\) and using
\eqref{eq:lyap-domination}, we obtain \eqref{eq:barrier-moments}. We next
apply It\^o's formula to \(A(X(\cdot))\) up to the stopping time \(\tau_R\)
and let \(R\to\infty\), which is possible as \(\tau_R\uparrow\zeta>T\) almost
surely by Theorem~\ref{thm:exact}; in this way, we obtain
\eqref{eq:barrier-ito}.
Finally, we apply Minkowski's inequality and the Burkholder--Davis--Gundy
(BDG) inequality to the integral form of \eqref{eq:sde} and to
\eqref{eq:barrier-ito}, and use \eqref{eq:barrier-moments} and the
boundedness of \(G\), to obtain
\eqref{eq:holder}.
\end{proof}

\subsection{Representative models}\label{subsec:representative-models}

We verify Assumptions~\ref{ass:invariance} and \ref{ass:moments} explicitly for two scalar
Allen--Cahn-type models, a vector-valued equation
on the unit ball, and a coupled logarithmic-potential system on the cube \((-1,1)^d\).

\subsubsection*{Polynomial Allen--Cahn SDE}\label{subsubsec:polynomial-model}

Let \(D=(-1,1)\) and \(\sigma\in\mathbb R\). Consider
\begin{equation}\label{eq:polynomial-model}
	dX(t)=\bigl(X(t)-X(t)^3\bigr)\,dt
	+\sigma\bigl(1-X(t)^2\bigr)^q\,dW(t),
	\qquad q\in\{1,2\},
\end{equation}
where \(\theta=0\). With \(A(x)=\operatorname{arctanh}x\), a direct
calculation shows that \(\mathcal L_0A(x)=x+\sigma^2x(1-x^2)^{2q-2}\) and
\(\mathcal L_1A(x)=\sigma(1-x^2)^{q-1}\). These functions and \(F\) are
bounded on \(D\), so \(V_p(y)=(1+y^2)^{p/2}\) satisfies
\eqref{eq:lyap-generator} and \eqref{eq:lyap-domination} for every fixed
\(p\ge2\).

\begin{remark}\label{rem:non-lamperti}
	The barrier is not unique: \(\widetilde A(x)=x/(1-x^2)\) also satisfies
	\eqref{eq:barrier-geometry}, and \(\mathcal L_0\widetilde A\) and
	\(\mathcal L_1\widetilde A\) grow at most linearly in \(|\widetilde A|\), so
	the same \(V_p\) applies. For \(q=2\) and \(\sigma\ne0\), the Lamperti
	transform
	\(\frac1\sigma\bigl(\frac{x}{2(1-x^2)}+\frac12\operatorname{arctanh}x\bigr)\)
	differs from both barriers. The admissible barrier is therefore not
	determined by the diffusion coefficient and need not be a Lamperti
	transform; what is required is
	\eqref{eq:barrier-geometry} together with \eqref{eq:lyap-generator} and
	\eqref{eq:lyap-domination}.
\end{remark}

\begin{remark}\label{rem:other-models}
 With \(A(x)=\log(x/(1-x))\) and \(V_p(y)=(1+y^2)^{p/2}\), both assumptions
hold for the SIS-type coefficients
\(F(x)=x(1-x)\), \(G(x)=\lambda x(1-x)\), and the Nagumo-type coefficients
\(F(x)=-x(1-x)^2\), \(G(x)=\lambda x(1-x)\).
\end{remark}

\subsubsection*{Logarithmic-potential SDE}\label{subsubsec:log-model}

Consider the boundary-singular scalar equation
\begin{equation}\label{eq:log-model}
	dX(t)
	=
	\bigl(\theta_cX(t)-\theta\operatorname{arctanh}X(t)\bigr)\,dt
	+\sigma(1-X(t)^2)\,dW(t),
	\qquad \theta>0,
\end{equation}
where \(D=(-1,1)\), \(\theta_c,\sigma\in\mathbb R\), and
\[
A(x)=\operatorname{arctanh}x,\qquad
f(x)=\theta_cx,\qquad
F(x)=f(x)-\theta A(x),\qquad
G(x)=\sigma(1-x^2).
\]
The corresponding It\^o coefficients are
\[
\mathcal L_0A(x)
=
\frac{\theta_cx-\theta A(x)}{1-x^2}
+\sigma^2x,
\qquad
\mathcal L_1A(x)=\sigma.
\]

\begin{proposition}\label{prop:log-moments}
	For every fixed \(p\ge2\), the coefficients in \eqref{eq:log-model}
		satisfy Assumptions~\ref{ass:invariance} and \ref{ass:moments} with
	\(V_p(y)=(1+y^2)^{p/2}\cosh^{2p}y\).
\end{proposition}

\begin{proof}
	The coefficients are locally Lipschitz on \((-1,1)\), \(G\) is bounded,
	and \(A\) satisfies \eqref{eq:barrier-geometry}. Moreover,
	\(V_p'/V_p\) and \(V_p''/V_p\) are bounded, while
	\[
	\mathcal L_0A(\tanh y)
	=
	(\theta_c\tanh y-\theta y)\cosh^2y+\sigma^2\tanh y,
	\qquad
	\mathcal L_1A(\tanh y)=\sigma .
	\]
		For large \(|y|\),
	\(\operatorname{sgn}(y)(\theta_c\tanh y-\theta y)\le -\frac{\theta}{2}|y|\),
	hence the negative part of \(\mathcal L_0A(\tanh y)\) gives
	\eqref{eq:lyap-generator}. The growth of \(V_p\) and the
	displayed expressions give \eqref{eq:lyap-domination}.
\end{proof}

\subsubsection*{Vector-valued Allen--Cahn-type SDE}
\label{subsec:ball-model}

Let $d=d_W\ge2$, $\sigma\ge0$, $\eta\in\mathbb R$, and
$K\in\mathbb R^{d\times d}$ be fixed.  We consider
\begin{equation}\label{eq:ball-model}
	\left\{
	\begin{aligned}
		dX(t)
		&=
		\bigl(1-|X(t)|^2\bigr)KX(t)\,dt
		+
		\sigma\bigl(1-|X(t)|^2\bigr)
		\Sigma_\eta(X(t))\,dW(t),\\
		X(0)&=x_0\in B_1(0),
	\end{aligned}
	\right.
\end{equation}
where
$
	\Sigma_\eta(x)
	=
	I_d+\eta x_1 e_1e_2^{\mathsf T},
$
and $e_1,e_2$ denote the first two vectors of the canonical basis of
$\mathbb R^d$.  The diffusion matrix in \eqref{eq:ball-model} is
state dependent and, when $\eta\ne0$, is non-diagonal.  The invariant domain is the open unit ball
$
D=B_1(0).
$
Set
\begin{equation}\label{eq:ball-data}
	A(x)=\frac{x}{1-|x|^2},\quad
	f(x)=F(x)=\bigl(1-|x|^2\bigr)Kx,\quad
	G(x)=\sigma\bigl(1-|x|^2\bigr)\Sigma_\eta(x).
\end{equation}

\begin{proposition}\label{prop:ball-moments}
	The barrier in \eqref{eq:ball-data} satisfies
	\eqref{eq:barrier-geometry}. For every fixed \(p\ge2\), the coefficients
	in \eqref{eq:ball-model} satisfy
		Assumptions~\ref{ass:invariance} and \ref{ass:moments} with
	\(V_p(y)=(1+|y|^2)^{p/2}\). As a consequence, equation \eqref{eq:ball-model} has a unique continuous
	strong solution which remains in \(B_1(0)\) on \([0,T]\)
	almost surely, and all conclusions of
	Lemma~\ref{lem:barrier-regularity} hold.
\end{proposition}

\begin{proof}
	For \(A(x)=x/(1-|x|^2)\), we have
	\(DA(x)=(1-|x|^2)^{-1}I_d+2(1-|x|^2)^{-2}xx^{\mathsf T}\), hence
	\(\langle v,DA(x)v\rangle\ge|v|^2\). On the convex set \(B_1(0)\), \(A\) is
	therefore monotone, while \(|A(x)|=|x|/(1-|x|^2)\to\infty\) as
	\(|x|\to1\), so \eqref{eq:barrier-geometry} follows. Using
	\(|F(x)|+|G(x)|\le C(1-|x|^2)\), differentiating \(A\), and recalling the
	definitions of \(\mathcal L_0\) and \(\mathcal L_1\), we obtain
	\begin{equation}\label{eq:ball-ito-growth}
		|\mathcal L_0A(x)|+|\mathcal L_1A(x)|
		\le
		C\left(1+\frac1{1-|x|^2}\right)
		\le C(1+|A(x)|).
	\end{equation}
	For \(V_p(y)=(1+|y|^2)^{p/2}\), we have
	\(|\nabla V_p(y)|\le C_p(1+|y|^2)^{(p-1)/2}\) and
	\(|D^2V_p(y)|\le C_p(1+|y|^2)^{(p-2)/2}\). Combining these bounds with
	\eqref{eq:ball-ito-growth}, we obtain \eqref{eq:lyap-generator}, and
	using also the boundedness of \(F\) and \(G\), we obtain
	\eqref{eq:lyap-domination}.
\end{proof}

	\begin{remark}
		The example above has a regular drift and therefore uses a purely numerical
		barrier. When $\eta\ne0$, the diffusion matrix is state dependent and
		non-diagonal, while the invariant domain is the non-product domain $B_1(0)$.
		In this case, neither a multidimensional Lamperti transformation nor the
		existing flow-based constructions for hypercubes apply directly, whereas the
		barrier-resolvent approach preserves the ball domain without these restrictions.
	\end{remark}

\subsubsection*{Coupled logarithmic-potential system}\label{subsubsec:coupled-log-model}

Let \(d\ge2\), \(\theta>0\), and \(\theta_c,\nu,\sigma\in\mathbb R\). We
consider \(d\) copies of \eqref{eq:log-model} coupled through a discrete
Laplacian,
\begin{equation}\label{eq:coupled-log-model}
\begin{aligned}
 dX_i(t)={}&\bigl[\theta_cX_i(t)+\nu(LX(t))_i
                 -\theta\operatorname{arctanh}X_i(t)\bigr]\,dt\\
 &+\sigma\bigl(1-X_i(t)^2\bigr)\,dW_i(t),\qquad i=1,\ldots,d,
\end{aligned}
\end{equation}
on \(D=(-1,1)^d\), where \(W_1,\ldots,W_d\) are independent Brownian
motions and \(L\) is the nearest-neighbor Laplacian with no-flux boundary
conditions, \((Lx)_1=x_2-x_1\), \((Lx)_d=x_{d-1}-x_d\), and
\((Lx)_i=x_{i-1}-2x_i+x_{i+1}\) for \(2\le i\le d-1\). Such nearest-neighbor coupling is common in stochastic lattice models; see \cite{Berglund2007}. We set
\[
A_i(x)=\operatorname{arctanh}x_i,\qquad
f(x)=\theta_cx+\nu Lx,\qquad
G(x)=\sigma\operatorname{diag}\bigl(1-x_1^2,\ldots,1-x_d^2\bigr),
\]
so that \(F=f-\theta A\) and \(d_W=d\). The barrier acts componentwise, and
\[
\bigl(\mathcal L_0A(x)\bigr)_i=\frac{F_i(x)}{1-x_i^2}+\sigma^2x_i,
\qquad
\mathcal L_1A(x)=\sigma I_d .
\]

\begin{proposition}\label{prop:coupled-log-moments}
	For every fixed \(p\ge2\), the coefficients in \eqref{eq:coupled-log-model}
	satisfy Assumptions~\ref{ass:invariance} and \ref{ass:moments} with
	\(V_p(y)=\sum_{i=1}^dv_p(y_i)\), where
	\(v_p(s)=(1+s^2)^{p/2}\cosh^{2p}s\).
\end{proposition}

The verification is componentwise and follows the proof of
Proposition~\ref{prop:log-moments}, with an additional bound for the coupling
term; it is given in Appendix~\ref{app:coupled-proof}.

\section{Barrier-balanced schemes}\label{sec:schemes}
\vspace{-2pt}
In this section, we introduce the barrier-balanced Euler (BBE) scheme and its
multidimensional Milstein extension, and prove their unique
solvability and strict domain preservation at every
time step. These properties follow from the barrier
conditions in \eqref{eq:barrier-geometry}, without the
additional moment assumptions needed for convergence.

Let \(N\in\mathbb N\), \(h=T/N\), \(t_n=nh\),
\(\Delta W_n=W(t_{n+1})-W(t_n)\), and \(X_0=x_0\). For
\(\gamma>0\), define \(Q_\gamma(x)=x+\gamma A(x)\), \(x\in D\), whose inverse \(Q_\gamma^{-1}=(I+\gamma A)^{-1}\) is called the
resolvent of \(A\) and is defined on all of \(\mathbb R^d\) under
\eqref{eq:barrier-geometry}; see Proposition~\ref{prop:resolvent}.

\subsection{Construction and strict preservation}

We define the barrier-balanced Euler (BBE) scheme for multidimensional
	SDEs.
Besides the coefficient \(\theta\) in \eqref{eq:drift-decomposition},
we introduce a numerical barrier coefficient \(\kappa\ge0\), independent
of \(h\), and assume
\begin{equation}\label{eq:parameter-condition}
	\theta\ge0,\qquad \kappa\ge0,\qquad \theta+\kappa>0.
\end{equation}
The two coefficients enter the BBE scheme through
\(\gamma_h=\theta h+\kappa h^{1/2}\), where \(\theta\) is fixed by the equation, while \(\kappa\) is chosen
in the discretization.

Treating \(f\) explicitly and the physical barrier implicitly, and adding
the numerical barrier-balancing term, we obtain
\[
	X_{n+1}-X_n
	=hf(X_n)-\theta hA(X_{n+1})+G(X_n)\Delta W_n
	-\kappa h^{1/2}\bigl(A(X_{n+1})-A(X_n)\bigr),
\]
which can be written equivalently as the BBE scheme
\begin{equation}\label{eq:unified-euler}
	Q_{\gamma_h}(X_{n+1})
	=X_n+\kappa h^{1/2}A(X_n)+hf(X_n)+G(X_n)\Delta W_n.
\end{equation}
For \(\theta=0\), the drift and weight reduce to \(f=F\) and
	\(\gamma_h=\kappa h^{1/2}\), so taking \(\kappa>0\) gives the
	numerical balanced weight \(h^{1/2}\).

The same barrier term can be combined with the multidimensional
Milstein correction, with a different numerical barrier weight.
\begin{remark}
	The powers of \(h\) in the numerical barrier weights of BBE and BBM
		are determined by the local error analysis. For a weight
		\(\kappa h^\rho\), by \eqref{eq:barrier-ito}, the balancing increment
		\(\kappa h^\rho(A(X(t_{n+1}))-A(X(t_n)))\) is of order \(h^{\rho+1/2}\) in
		\(L^p\), and its conditional mean is of order \(h^{\rho+1}\), so the local
		estimates for strong orders \(1/2\) and \(1\) require \(\rho\ge1/2\) and
		\(\rho\ge1\), respectively. We use the critical choices \(\rho=1/2\) for
		BBE and \(\rho=1\) for BBM; they are not meant to be computationally
		optimal.
\end{remark}

For the BBM scheme, assume \(G\in C^1(D;\mathbb R^{d\times d_W})\),
put \(H_{jk}(x)=DG_k(x)G_j(x)\), and write
\[
 I_{jk}^n=\int_{t_n}^{t_{n+1}}\int_{t_n}^{s}dW_j(u)\,dW_k(s),
 \qquad
 \mathcal M_n(x)=\sum_{j,k=1}^{d_W}H_{jk}(x)I_{jk}^n.
\]
With \(\gamma_h=(\theta+\kappa)h\), define
\begin{equation}\label{eq:unified-milstein}
 Q_{\gamma_h}(X_{n+1})
 =X_n+\kappa hA(X_n)+hf(X_n)+G(X_n)\Delta W_n+\mathcal M_n(X_n).
\end{equation}
For \(d=d_W=1\), the identity
\(I_{11}^n=\tfrac12((\Delta W_n)^2-h)\) gives the scalar correction
\(\mathcal M_n(x)=\tfrac12G(x)G'(x)((\Delta W_n)^2-h)\).
Under the commutativity condition
\begin{equation}\label{eq:commutative-noise}
 H_{jk}(x)=H_{kj}(x),\qquad x\in D,\quad 1\le j,k\le d_W,
\end{equation}
It\^o's product rule gives
\(I_{jk}^n+I_{kj}^n=\Delta W_{n,j}\Delta W_{n,k}-\delta_{jk}h\), so
\begin{equation}\label{eq:commutative-milstein}
 \mathcal M_n(x)
 =\frac12\sum_{j,k=1}^{d_W}H_{jk}(x)
 \bigl(\Delta W_{n,j}\Delta W_{n,k}-\delta_{jk}h\bigr),
\end{equation}
and condition \eqref{eq:commutative-noise} is needed only for this expression,
not for \eqref{eq:unified-milstein}. Without commutativity, the full
iterated integrals require additional simulation, as discussed in
\cite{BeynIsaakKruse2017}, while the analysis below uses the exact
\(I_{jk}^n\).

\begin{theorem}\label{thm:strict-preservation}
	If \(A\) satisfies \eqref{eq:barrier-geometry} and
		\eqref{eq:parameter-condition} holds, then for every \(h>0\),
		\(X_0\in D\), and every finite sequence of Brownian increments, the
		BBE scheme \eqref{eq:unified-euler} has a unique solution in \(D\) at every step; in particular,
	\begin{equation}\label{eq:discrete-preservation}
		\mathbb P(X_n\in D\text{ for every }0\le n\le N)=1.
	\end{equation}
\end{theorem}

\begin{proof}
	For any \(X_n\in D\), we have \(\gamma_h>0\) by
	\eqref{eq:parameter-condition}, so Proposition~\ref{prop:resolvent} shows that
	the BBE scheme is well defined, with
	\[
	X_{n+1}=Q_{\gamma_h}^{-1}\bigl(
	X_n+\kappa h^{1/2}A(X_n)+hf(X_n)+G(X_n)\Delta W_n\bigr)\in D,
	\]
	where the argument of \(Q_{\gamma_h}^{-1}\) is finite for every
	\(X_n\in D\). The value is unique since
		\(Q_{\gamma_h}^{-1}\) is single-valued.
	Starting from \(X_0\in D\), induction shows that \(X_n\in D\) at every
	time step, which proves \eqref{eq:discrete-preservation}.
	As \(Q_{\gamma_h}^{-1}\) is continuous, \((X_n)\) is adapted.
\end{proof}
\begin{corollary}\label{cor:milstein-preservation}
 If \(A\) satisfies \eqref{eq:barrier-geometry},
 \(G\in C^1(D;\mathbb R^{d\times d_W})\), and
 \eqref{eq:parameter-condition} holds, then for every \(h>0\),
 \(X_0\in D\), and every finite collection of Brownian increments
 and iterated integrals, the BBM scheme \eqref{eq:unified-milstein}
 has a unique solution in \(D\) at every time step; in particular,
 \(\mathbb P(X_n\in D\text{ for every }0\le n\le N)=1\).
\end{corollary}

\subsection{Properties of the resolvent}
\begin{proposition}\label{prop:resolvent}
 If \(A\) satisfies \eqref{eq:barrier-geometry}, then for
 every \(\gamma>0\), the map \(Q_\gamma:D\to\mathbb R^d\) is a
 bijection satisfying
\begin{equation}\label{eq:nonexpansive}
 |Q_\gamma^{-1}(u)-Q_\gamma^{-1}(v)|\le |u-v|,
 \qquad u,v\in\mathbb R^d.
 \end{equation}
 
\end{proposition}

\begin{proof}
By using the monotonicity of \(A\), for \(x,y\in D\),
\begin{align*}
 |x-y|^2
 &\le |x-y|^2+\gamma\langle x-y,A(x)-A(y)\rangle\\
 &=\langle x-y,Q_\gamma(x)-Q_\gamma(y)\rangle
 \le |x-y|\,|Q_\gamma(x)-Q_\gamma(y)|,
\end{align*}
hence \(Q_\gamma\) is injective. Differentiating the
monotonicity inequality at an interior point, we obtain
\(	\langle v,DA(x)v\rangle\ge0\), and consequently
\(\langle v,DQ_\gamma(x)v\rangle=|v|^2+\gamma\langle v,DA(x)v\rangle\ge |v|^2\),
so \(DQ_\gamma(x)\) is nonsingular and \(Q_\gamma(D)\) is open
by the inverse function theorem.

To show that \(Q_\gamma(D)\) is closed, let
\(Q_\gamma(x_k)\to u\in\mathbb R^d\). As \(D\) is bounded and
\(Q_\gamma(x_k)\) converges, we have 
$
|A(x_k)|
=\gamma^{-1}|Q_\gamma(x_k)-x_k|
\le C,
$
so the sequence \(\{x_k\}\) is contained in a sublevel set of
\(|A|\), which is compact in \(D\) by
\eqref{eq:barrier-geometry}. Passing to a subsequence, we may assume
that \(x_k\to x\in D\), and the continuity of \(Q_\gamma\) gives
\(Q_\gamma(x)=u\), proving that \(Q_\gamma(D)\) is closed.
Together with the openness proved above, \(Q_\gamma(D)\) is a nonempty
subset of \(\mathbb R^d\) that is both open and closed; since \(\mathbb R^d\) is connected,
$
Q_\gamma(D)=\mathbb R^d.
$

Finally, if \(Q_\gamma(x)=u\) and \(Q_\gamma(y)=v\), the estimate at the
beginning of the proof gives
$
|x-y|\le |u-v|,
$
which proves \eqref{eq:nonexpansive}.
\end{proof}

\subsection{Comparison with related schemes}

Table~\ref{tab:method-comparison} compares several representative boundary-
and domain-preserving schemes, including the balanced implicit and balanced Milstein methods (BIM/BMM) \cite{MilsteinPlatenSchurz1998,KahlSchurz2006}, the balanced implicit split-step (BISS) method \cite{DangerfieldEtAl2012}, Lamperti-based backward Euler and splitting methods \cite{NeuenkirchSzpruch2014,Ulander2024}, and recent multidimensional schemes for hypercube-valued SDEs \cite{ErdoganLord2026,BrehierCohen2026}. 

\begin{table}[tbp]
	\centering
	\caption{Structural comparison of representative boundary- and domain-preserving schemes.}
	\label{tab:method-comparison}
	\footnotesize
	\setlength{\tabcolsep}{2.3pt}
	\begin{tabular}{@{}lccccccc@{}}
		\toprule
		Method
		& \shortstack{Strictly\\in $D$}
		& \shortstack{Strong\\order}
		& $d>1$
		& \shortstack{Non-\\product $D$}
		& \shortstack{Singular\\drift}
		& \shortstack{$\sqrt{\cdot}$-type\\$G$}
		& Step\\
		\midrule
		BIM/BMM \cite{MilsteinPlatenSchurz1998,KahlSchurz2006}
		& $\checkmark$ & $1/2,\ 1$ & $\checkmark$ & $\times$ & $\times$ & $\checkmark^{*}$ & implicit\\
		BISS \cite{DangerfieldEtAl2012}
		& $\times$ & $-$ & $\times$ & $\times$ & $\times$ & $\checkmark$ & implicit\\
		BEM \cite{NeuenkirchSzpruch2014}
		& $\checkmark$ & $1$ & $\times$ & $\times$ & $\checkmark$ & $\checkmark$ & implicit\\
		LS \cite{Ulander2024}
		& $\checkmark$ & $1$ & $\times$ & $\times$ & $\times$ & $\times$ & explicit\\
		Erdo\u{g}an--Lord \cite{ErdoganLord2026}
		& $\checkmark$ & $1/2$ & $\checkmark$ & $\times$ & $\times$ & $\times$ & explicit\\
		Br\'ehier--Cohen \cite{BrehierCohen2026}
		& $\checkmark$ & $1/2$ ($1$ if $d_W=1$) & $\checkmark$ & $\times$ & $\times$ & $\times$ & explicit\\
		PEM \cite{Pettersson2000}
		& $\times$ & -- & $\checkmark$ & $\checkmark$ & $\times$ & $\times$ & explicit+proj.\\
		BBE
		& $\checkmark$ & $1/2$ & $\checkmark$ & $\checkmark$ & $\checkmark$ & $\triangle$ & implicit\\
		BBM
		& $\checkmark$ & $1$ & $\checkmark$ & $\checkmark$ & $\checkmark$ & $\times$ & implicit\\
		\bottomrule
	\end{tabular}

	\vspace{0.4em}
	\begin{minipage}{0.98\textwidth}
		\footnotesize
		A check mark indicates that the property is covered by the results
		of the cited reference (for BBE and BBM, by the present article) under
		its stated assumptions, and a cross that it is not; $\triangle$ refers
		to Proposition~\ref{prop:square-root-convergence}, $^*$ positivity is proved for square-root diffusions,
		but no strong rate is established. PEM keeps the numerical
		value in $\overline D$ but not in general in $D$, so coefficients
		singular at $\partial D$ cannot in general be evaluated after a projected
		value reaches the boundary; the convergence result of
		\cite{Pettersson2000} for convex constraints gives no standard algebraic
		strong order. For BBM, the general result uses the full iterated
		integrals, while \eqref{eq:commutative-noise} permits the
		Brownian-increment formula \eqref{eq:commutative-milstein}.
	\end{minipage}
\vspace{-2mm}
\end{table}

\section{Strong convergence}\label{sec:convergence}
\vspace{-2pt}
In this section, we establish the maximal strong convergence, i.e., for
\(\bigl(\mathbb E\max_{n\le N}|X(t_n)-X_n|^p\bigr)^{1/p}\), of the BBE and multidimensional
BBM schemes, with orders \(1/2\) and \(1\), respectively.
Throughout, let \(p\ge2\), \(0<h\le1\), \(Nh=T\), and let
\(\theta,\kappa\) satisfy \eqref{eq:parameter-condition}.
The constant \(C\) below may change from line to line but is independent of
\(h\) and \(N\).

\subsection{One-step error estimates}\label{subsec:local-errors}

We first record the balancing increment estimates used below. Under
Assumptions~\ref{ass:invariance} and \ref{ass:moments},
\eqref{eq:barrier-ito} gives
\begin{align*}
	\bigl\|
	\kappa h^{1/2}
	\bigl(A(X(t_{n+1}))-A(X(t_n))\bigr)
	\bigr\|_{L^p}
	&\le C\kappa h,\\
	\bigl\|
	\mathbb E\bigl[
	\kappa h^{1/2}
	\bigl(A(X(t_{n+1}))-A(X(t_n))\bigr)
	\mid\mathcal F_{t_n}
	\bigr]
	\bigr\|_{L^p}
	&\le C\kappa h^{3/2}.
\end{align*}

\begin{assumption}\label{ass:euler-convergence}
	Assumptions~\ref{ass:invariance} and \ref{ass:moments} hold at the
	fixed exponent \(p\ge2\), and
	\(F=f-\theta A\), where \(f,G\) are bounded and Lipschitz on \(D\).
\end{assumption}
For the BBE scheme, set \(\gamma_h=\theta h+\kappa h^{1/2}\) and define
the one-step error by
\begin{align}
	\mathcal R^{\mathrm{E}}_{n+1}
	={}&Q_{\gamma_h}(X(t_{n+1}))-X(t_n)
	-\kappa h^{1/2}A(X(t_n))-hf(X(t_n))\notag\\
	&-G(X(t_n))\Delta W_n.
	\label{eq:euler-defect-definition}
\end{align}

\begin{lemma}\label{lem:euler-local}
	Under Assumption~\ref{ass:euler-convergence}, the one-step error
	\eqref{eq:euler-defect-definition} satisfies
\begin{align}
	\bigl\|
	\mathbb E[\mathcal R^{\mathrm E}_{n+1}\mid\mathcal F_{t_n}]
	\bigr\|_{L^p}
	\le Ch^{3/2},
	\label{eq:euler-local-mean}\\
	\|\mathcal R^{\mathrm E}_{n+1}\|_{L^p}
	+
	\bigl\|
	\mathcal R^{\mathrm E}_{n+1}
	-\mathbb E[\mathcal R^{\mathrm E}_{n+1}\mid\mathcal F_{t_n}]
	\bigr\|_{L^p}
	\le Ch,
	\label{eq:euler-local-centered}
\end{align}
	uniformly for \(0\le n<N\).
\end{lemma}

\begin{proof}
	\emph{Step 1: Decomposition of the one-step error.}
	By substituting the integral equation for the exact solution into
	\eqref{eq:euler-defect-definition}, the error can be written as
	\begin{align}
		\mathcal R^{\mathrm{E}}_{n+1}
				={}&\int_{t_n}^{t_{n+1}}\bigl(f(X(s))-f(X(t_n))\bigr)\,ds
		+\theta\int_{t_n}^{t_{n+1}}
		\bigl(A(X(t_{n+1}))-A(X(s))\bigr)\,ds\notag\\
		&+\kappa h^{1/2}\bigl(A(X(t_{n+1}))-A(X(t_n))\bigr)
		+\int_{t_n}^{t_{n+1}}\bigl(G(X(s))-G(X(t_n))\bigr)\,dW(s).
		\label{eq:euler-residual-raw}
	\end{align}
 For the physical barrier term $\theta\int_{t_n}^{t_{n+1}}
 \bigl(A(X(t_{n+1}))-A(X(s))\bigr)\,ds$, substituting \eqref{eq:barrier-ito} and applying Fubini's theorem gives
\begin{align}
	&\theta\int_{t_n}^{t_{n+1}}
	\bigl(A(X(t_{n+1}))-A(X(s))\bigr)\,ds\notag\\
	&\quad=\theta\int_{t_n}^{t_{n+1}}\int_s^{t_{n+1}}
	\mathcal L_0A(X(u))\,du\,ds
	+\theta\int_{t_n}^{t_{n+1}}\int_s^{t_{n+1}}
	\mathcal L_1A(X(u))\,dW(u)\,ds\notag\\
	&\quad=\theta\int_{t_n}^{t_{n+1}}
	(u-t_n)\mathcal L_0A(X(u))\,du
	+\theta\int_{t_n}^{t_{n+1}}
	(u-t_n)\mathcal L_1A(X(u))\,dW(u).
	\notag
\end{align}
	Inserting this identity and \eqref{eq:barrier-ito} into
	\eqref{eq:euler-residual-raw}, we obtain
		\(\mathcal R^{\mathrm{E}}_{n+1}=J_{n,1}+J_{n,2}+J_{n,3}+J_{n,4}\), where
		\begin{align*}
		J_{n,1}&=\int_{t_n}^{t_{n+1}}
		\bigl(f(X(s))-f(X(t_n))\bigr)\,ds,\\
		J_{n,2}&=\int_{t_n}^{t_{n+1}}
		\bigl(\kappa h^{1/2}+\theta(s-t_n)\bigr)
		\mathcal L_0A(X(s))\,ds,\\
		J_{n,3}&=\int_{t_n}^{t_{n+1}}
		\bigl(G(X(s))-G(X(t_n))\bigr)\,dW(s),\\
		J_{n,4}&=\int_{t_n}^{t_{n+1}}
		\bigl(\kappa h^{1/2}+\theta(s-t_n)\bigr)
		\mathcal L_1A(X(s))\,dW(s).
	\end{align*}

	\noindent\emph{Step 2: Estimates of the local terms.}
	For \(J_{n,1}\), by Minkowski's inequality, the Lipschitz continuity
	of \(f\), and \eqref{eq:holder},
		\[
		\|J_{n,1}\|_{L^p}
		\le\int_{t_n}^{t_{n+1}}
		\|f(X(s))-f(X(t_n))\|_{L^p}\,ds
		\le C\int_{t_n}^{t_{n+1}}(s-t_n)^{1/2}\,ds
		\le Ch^{3/2}.
	\]
	For \(J_{n,3}\), applying the continuous
	Burkholder--Davis--Gundy inequality and Minkowski's inequality for the
	square function, followed by \eqref{eq:holder}, we obtain
			\begin{align*}
		\|J_{n,3}\|_{L^p}
		&\le C_p\left(\int_{t_n}^{t_{n+1}}
		\|G(X(s))-G(X(t_n))\|_{L^p}^2\,ds\right)^{1/2}\\
		&\le C\left(\int_{t_n}^{t_{n+1}}(s-t_n)\,ds\right)^{1/2}
		\le Ch.
	\end{align*}
	The terms \(J_{n,2}\) and \(J_{n,4}\) contain the common weight
	\(b_h(s)=\kappa h^{1/2}+\theta(s-t_n)\), which satisfies
	\(0\le b_h(s)\le\kappa h^{1/2}+\theta h\le Ch^{1/2}\) for
	\(s\in[t_n,t_{n+1}]\). Applying Minkowski's inequality to \(J_{n,2}\) and
	the BDG inequality to \(J_{n,4}\), together with
	\eqref{eq:barrier-moments}, we obtain
	\[
		\|J_{n,2}\|_{L^p}\le C\int_{t_n}^{t_{n+1}}b_h(s)\,ds\le Ch^{3/2},
		\qquad
		\|J_{n,4}\|_{L^p}\le C_p\Bigl(\int_{t_n}^{t_{n+1}}b_h(s)^2\,ds\Bigr)^{1/2}
		\le Ch.
	\]

	\noindent\emph{Step 3: Conditional expectation and centered error.}
	Thanks to the zero conditional means of \(J_{n,3}\) and
	\(J_{n,4}\), the conditional expectation of the one-step error can be estimated by
	conditional Jensen's inequality as
		\[
		\|\mathbb E[\mathcal R^{\mathrm{E}}_{n+1}\mid\mathcal F_{t_n}]\|_{L^p}
		=\|\mathbb E[J_{n,1}+J_{n,2}\mid\mathcal F_{t_n}]\|_{L^p}
		\le\|J_{n,1}\|_{L^p}+\|J_{n,2}\|_{L^p}\le Ch^{3/2},
	\]
	and, since \(\|\mathcal R^{\mathrm{E}}_{n+1}\|_{L^p}\le Ch\) by the four
	termwise estimates, its centered part satisfies
		\[
		\|\mathcal R^{\mathrm{E}}_{n+1}
		-\mathbb E[\mathcal R^{\mathrm{E}}_{n+1}\mid\mathcal F_{t_n}]\|_{L^p}
		\le\|\mathcal R^{\mathrm{E}}_{n+1}\|_{L^p}
		+\|\mathbb E[\mathcal R^{\mathrm{E}}_{n+1}\mid\mathcal F_{t_n}]\|_{L^p}
		\le Ch.
	\]
\end{proof}

\subsection{Strong convergence}\label{subsec:strong-convergence}
\begin{lemma}\label{lem:numerical-barrier-moment}
	Under Assumption~\ref{ass:euler-convergence}, with
	\(\gamma_h=\theta h+\kappa h^{1/2}\), we have
	\begin{equation}\label{eq:numerical-barrier-moment}
		\sup_{0\le n\le N}
		\left(
		\|Q_{\gamma_h}(X_n)\|_{L^p}
		+\|\gamma_h A(X_n)\|_{L^p}
		\right)
		\le C.
	\end{equation}
\end{lemma}

\begin{proof}
	For the BBE scheme, using
	\(\gamma_h=\theta h+\kappa h^{1/2}\), we write
		\[
		Q_{\gamma_h}(X_{n+1})
		=
		\frac{\kappa h^{1/2}}{\gamma_h}
		Q_{\gamma_h}(X_n)
		+\frac{\theta h}{\gamma_h}X_n
		+h f(X_n)
		+G(X_n)\Delta W_n,
	\]
	and iterating this equality gives
	\begin{align}
		Q_{\gamma_h}(X_n)
		={}&
		\left(\frac{\kappa h^{1/2}}{\gamma_h}\right)^n
		Q_{\gamma_h}(X_0)
		+
		\frac{\theta h}{\gamma_h}
		\sum_{j=0}^{n-1}
		\left(\frac{\kappa h^{1/2}}{\gamma_h}\right)^{n-1-j}X_j
		\notag\\
		&+
		\sum_{j=0}^{n-1}
		\left(\frac{\kappa h^{1/2}}{\gamma_h}\right)^{n-1-j}
		\bigl(hf(X_j)+G(X_j)\Delta W_j\bigr).
		\label{eq:Q-numerical-expansion}
	\end{align}
		The weights satisfy \(0\le\alpha_h:=\kappa h^{1/2}/\gamma_h\le1\) and
	\(\theta h/\gamma_h=1-\alpha_h\), and therefore
	\((1-\alpha_h)\sum_{j=0}^{n-1}\alpha_h^{n-1-j}\le1\) and
	\(h\sum_{j=0}^{n-1}\alpha_h^{n-1-j}\le nh\le T\).
	Theorem~\ref{thm:strict-preservation} gives \(X_j\in D\) almost surely,
	and \(D\) is bounded, while \(f\) and \(G\) are bounded under
	Assumption~\ref{ass:euler-convergence}. As a result, the initial term and the deterministic sums on the right-hand side of
	\eqref{eq:Q-numerical-expansion} are bounded in \(L^p\), uniformly in
	\(n\) and \(h\).
	
	For the stochastic term, we use the discrete BDG inequality and the
	boundedness of \(G\) to obtain the bound
	\(C_p\bigl(h\sum_{j=0}^{n-1}(\kappa h^{1/2}/\gamma_h)^{2(n-1-j)}\|G(X_j)\|_{L^p}^2\bigr)^{1/2}\le C(nh)^{1/2}\le C\).
		This yields \(\sup_{0\le n\le N}\|Q_{\gamma_h}(X_n)\|_{L^p}\le C\) for
	the BBE scheme.
	
Writing \(\gamma_hA(X_n)=Q_{\gamma_h}(X_n)-X_n\) and using the preceding bound, together with \(X_n\in D\) and the boundedness of \(D\), we obtain \(\sup_{0\le n\le N}\|\gamma_h A(X_n)\|_{L^p}\le C\).
\end{proof}
\begin{theorem}\label{thm:strong-convergence}
	Let \(X(t)\) denote the exact solution of \eqref{eq:sde} with
	\(X(0)=x_0\), and let \(\{X_n\}_{n=0}^N\) denote the BBE solution on the
	grid \(t_n=nh\). Under
	Assumption~\ref{ass:euler-convergence}, there exists a constant
	\(C>0\), independent of \(h\) and \(N\), such that the BBE scheme
	\eqref{eq:unified-euler} with
	\(\gamma_h=\theta h+\kappa h^{1/2}\) satisfies
	\begin{equation}\label{eq:euler-rate}
		\mathbb E\max_{0\le n\le N}|X(t_n)-X_n|^p
		\le Ch^{p/2}.
	\end{equation}
\end{theorem}
\begin{proof}
	Exact and numerical preservation follow from
	Theorems~\ref{thm:exact} and \ref{thm:strict-preservation}.

	\noindent
		\emph{Step 1: Error representation and stability.}
	Define \(e_n=X(t_n)-X_n\) and
	\begin{equation}\label{eq:error-notation}
		\widehat e_n
		=Q_{\gamma_h}(X(t_n))-Q_{\gamma_h}(X_n)
		=e_n+\gamma_h\bigl(A(X(t_n))-A(X_n)\bigr).
	\end{equation}
	By the monotonicity of \(A\),
	\begin{equation}\label{eq:error-ordering}
		|e_n|
		\le
		\bigl|
		e_n+\kappa h^{1/2}
		\bigl(A(X(t_n))-A(X_n)\bigr)
		\bigr|
		\le|\widehat e_n|.
	\end{equation}
	It is therefore enough to prove
	\begin{equation}\label{eq:abstract-rate}
		\mathbb E\max_{0\le n\le N}|\widehat e_n|^p
		\le Ch^{p/2}.
	\end{equation}
Set \(\mathcal S_n=(G(X(t_n))-G(X_n))\Delta W_n\).
		Using the definition of the one-step error and the BBE scheme, we obtain
	\begin{equation}\label{eq:common-error-recursion}
		\widehat e_{n+1}
		=I_{n,1}+I_{n,2}+I_{n,3},
	\end{equation}
	where
	\begin{gather}
		I_{n,1}
		=e_n
		+\kappa h^{1/2}
		\bigl(A(X(t_n))-A(X_n)\bigr)
		+h\bigl(f(X(t_n))-f(X_n)\bigr),
		\notag\\
		I_{n,2}
		=
		\mathcal S_n
		+\mathcal R^{\mathrm E}_{n+1}
		-\mathbb E[
		\mathcal R^{\mathrm E}_{n+1}\mid\mathcal F_{t_n}],
		\qquad
		I_{n,3}
		=
		\mathbb E[
		\mathcal R^{\mathrm E}_{n+1}\mid\mathcal F_{t_n}].\notag
	\end{gather}
	The terms \(I_{n,1}\) and \(I_{n,3}\) are
	\(\mathcal F_{t_n}\)-measurable, while
	$
	\mathbb E[I_{n,2}\mid\mathcal F_{t_n}]=0.
	$
	Let \(L_f\) denote the Lipschitz constant of \(f\), and put
	\(u_n=e_n+\kappa h^{1/2}(A(X(t_n))-A(X_n))\). Expanding the
	square and using \eqref{eq:error-ordering}, we obtain
	\begin{align}
		|I_{n,1}|^2
		&\le
		|u_n|^2+2L_fh|u_n|\,|e_n|+L_f^2h^2|e_n|^2\notag\\
		&\le(1+2L_fh+L_f^2h^2)|\widehat e_n|^2
		\le(1+Ch)|\widehat e_n|^2,
		\label{eq:deterministic-stability}
	\end{align}
	
			\noindent\emph{Step 2: Estimates of the stochastic terms.}
	Since \(\Delta W_n\) is independent of \(\mathcal F_{t_n}\) and
	\(\mathbb E[|\Delta W_n|^p\mid\mathcal F_{t_n}]\le Ch^{p/2}\), the Lipschitz
	continuity of \(G\) and \eqref{eq:error-ordering} give
	\begin{equation}\label{eq:stochastic-group-bound}
		\mathbb E[|\mathcal S_n|^p\mid\mathcal F_{t_n}]
		\le Ch^{p/2}|e_n|^p\le Ch^{p/2}|\widehat e_n|^p,
		\qquad
		\mathbb E[\mathcal S_n\mid\mathcal F_{t_n}]=0.
	\end{equation}
			\noindent\emph{Step 3: Squared error estimate.}
	By Lemma~\ref{lem:numerical-barrier-moment} and \eqref{eq:barrier-moments},
	\(\sup_{0\le n\le N}(\|\widehat e_n\|_{L^p}+\|I_{n,1}\|_{L^p})\le C\).
	Moreover, from \eqref{eq:stochastic-group-bound} and
	\eqref{eq:euler-local-centered}, we obtain
	\(\|I_{n,2}\|_{L^p}\le C(h^{1/2}+h)\), so that
	\(\langle I_{n,1},I_{n,2}\rangle\in L^{p/2}\) by H\"older's inequality.
		From \eqref{eq:common-error-recursion}, we then use
	\(|a+b|^2\le(1+h)|a|^2+(1+h^{-1})|b|^2\le(1+h)|a|^2+2h^{-1}|b|^2\)
	with \(a=I_{n,1}+I_{n,2}\) and \(b=I_{n,3}\).
	Expanding the first square and applying
	\eqref{eq:deterministic-stability}, we obtain
	\begin{align}
		|\widehat e_{n+1}|^2
		&\le
		(1+h)|I_{n,1}|^2
		+2(1+h)\langle I_{n,1},I_{n,2}\rangle
		+(1+h)|I_{n,2}|^2
		+2h^{-1}|I_{n,3}|^2\notag\\
		&\le
		(1+Ch)|\widehat e_n|^2
		+2(1+h)\langle I_{n,1},I_{n,2}\rangle
		+C|I_{n,2}|^2
		+Ch^{-1}|I_{n,3}|^2.
		\label{eq:one-step-square}
	\end{align}
	Let \(0\le m<N\). Summing \eqref{eq:one-step-square} from
	\(n=0\) to \(k-1\), taking the maximum over
	\(0\le k\le m+1\), raising to the power \(p/2\), and taking
	expectations, we obtain
	\begin{align}
		\mathbb E\max_{0\le k\le m+1}|\widehat e_k|^p
		&\le
		C\mathbb E\left(
		h\sum_{n=0}^m|\widehat e_n|^2
		\right)^{p/2}\notag\\
		&\quad
		+C\mathbb E\max_{0\le k\le m+1}
		\left|
		\sum_{n=0}^{k-1}
		\langle I_{n,1},I_{n,2}\rangle
		\right|^{p/2}\notag\\
		&\quad
		+C\mathbb E\left(
		\sum_{n=0}^m|I_{n,2}|^2
		+h^{-1}\sum_{n=0}^m|I_{n,3}|^2
		\right)^{p/2}\notag\\
		&=:I_1(m)+I_2(m)+I_3(m).
		\label{eq:I-reduction}
	\end{align}
	As \((m+1)h\le T\), we obtain by H\"older's inequality
	\[
		I_1(m)
		\le
		C((m+1)h)^{p/2-1}
		h\sum_{n=0}^m
		\mathbb E|\widehat e_n|^p
		\le
		Ch\sum_{n=0}^m
		\mathbb E\max_{0\le j\le n}|\widehat e_j|^p.
	\]
	
	We next estimate \(I_3(m)\). By H\"older's inequality, the tower property,
	\eqref{eq:stochastic-group-bound}, Lemma~\ref{lem:euler-local}, and \((m+1)h\le T\), we obtain
	\begin{align}
		\mathbb E\Bigl(\sum_{n=0}^m|\mathcal S_n|^2\Bigr)^{p/2}
		&\le(m+1)^{p/2-1}\sum_{n=0}^m\mathbb E|\mathcal S_n|^p
		\le Ch\sum_{n=0}^m\mathbb E\max_{0\le j\le n}|\widehat e_j|^p,
		\notag\\
		\mathbb E\Bigl(\sum_{n=0}^m
		|\mathcal R^{\mathrm E}_{n+1}-I_{n,3}|^2\Bigr)^{p/2}
		&\le(m+1)^{p/2-1}\sum_{n=0}^m
		\|\mathcal R^{\mathrm E}_{n+1}-I_{n,3}\|_{L^p}^p
		\le Ch^{p/2},
		\notag\\
		\mathbb E\Bigl(h^{-1}\sum_{n=0}^m|I_{n,3}|^2\Bigr)^{p/2}
		&\le h^{-p/2}(m+1)^{p/2-1}\sum_{n=0}^m\|I_{n,3}\|_{L^p}^p
		\le Ch^{p/2}.
		\label{eq:mean-square-sum}
	\end{align}
	As \(|I_{n,2}|^2\le2|\mathcal S_n|^2
	+2|\mathcal R^{\mathrm E}_{n+1}-I_{n,3}|^2\), it follows that
	\begin{equation}\label{eq:In2-square-sum}
		\mathbb E\Bigl(\sum_{n=0}^m|I_{n,2}|^2\Bigr)^{p/2}
		\le
		Ch\sum_{n=0}^m
		\mathbb E\max_{0\le j\le n}|\widehat e_j|^p
		+Ch^{p/2},
	\end{equation}
	and, using also \eqref{eq:mean-square-sum}, we obtain
	\[
		I_3(m)
		\le
		Ch\sum_{n=0}^m
		\mathbb E\max_{0\le j\le n}|\widehat e_j|^p
		+Ch^{p/2}.
	\]
	It remains to estimate \(I_2(m)\). As \(I_{n,1}\) is \(\mathcal F_{t_n}\)-measurable and
	\(\mathbb E[I_{n,2}\mid\mathcal F_{t_n}]=0\), the partial sums
	\(\sum_{n=0}^{k-1}\langle I_{n,1},I_{n,2}\rangle\)
	form a real-valued \(L^{p/2}\)-martingale. For \(p>2\), we apply the
	discrete Burkholder--Davis--Gundy inequality at exponent \(p/2\); for
	\(p=2\), we apply the discrete Davis inequality, whose constant \(6\) is
	taken from \cite[Theorems~1.1--1.2]{BeiglbockSiorpaes2015}. Combining
	this with \eqref{eq:deterministic-stability} and Young's inequality, we
	obtain in both cases
	\begin{align}
		I_2(m)
		&\le
		C_p\mathbb E\Bigl(
		\sum_{n=0}^m
		|\langle I_{n,1},I_{n,2}\rangle|^2
		\Bigr)^{p/4}
		\le
		C_p\mathbb E\Bigl[
		\max_{0\le j\le m+1}
		|\widehat e_j|^{p/2}
		\Bigl(
		\sum_{n=0}^m|I_{n,2}|^2
		\Bigr)^{p/4}
		\Bigr]\notag\\
		&\le
		\frac14
		\mathbb E\max_{0\le j\le m+1}|\widehat e_j|^p
		+
		C\mathbb E\Bigl(
		\sum_{n=0}^m|I_{n,2}|^2
		\Bigr)^{p/2},
		\notag
	\end{align}
	and, by \eqref{eq:In2-square-sum},
	\[
		I_2(m)
		\le
		\frac14
		\mathbb E\max_{0\le j\le m+1}|\widehat e_j|^p
		+Ch\sum_{n=0}^m
		\mathbb E\max_{0\le j\le n}|\widehat e_j|^p
		+Ch^{p/2}.
	\]
	
			\noindent\emph{Step 4: Discrete Gronwall inequality.}
	Inserting the bounds for \(I_1(m)\), \(I_2(m)\), and \(I_3(m)\) into
	\eqref{eq:I-reduction}, we obtain
		\[
		\mathbb E\max_{0\le k\le m+1}|\widehat e_k|^p
		\le
		\frac14
		\mathbb E\max_{0\le k\le m+1}|\widehat e_k|^p
		+Ch\sum_{n=0}^m
		\mathbb E\max_{0\le j\le n}|\widehat e_j|^p
		+Ch^{p/2}.
	\]
	Applying the discrete Gronwall inequality and using \((m+1)h\le T\),
	we obtain
	\(\mathbb E\max_{0\le k\le m+1}|\widehat e_k|^p\le Ch^{p/2}e^{C(m+1)h}
	\le C_T h^{p/2}\). Taking \(m=N-1\), we obtain
	\eqref{eq:abstract-rate}. Finally, by \eqref{eq:error-ordering},
	\(\mathbb E\max_{0\le n\le N}|e_n|^p\le\mathbb E\max_{0\le n\le N}|\widehat e_n|^p
	\le Ch^{p/2}\).

\end{proof}

We now turn to the multidimensional BBM scheme, whose order-one
strong convergence requires the following additional regularity assumptions.
\begin{assumption}\label{ass:milstein-convergence}
 Suppose that Assumptions~\ref{ass:invariance} and \ref{ass:moments}
 hold at the fixed exponent \(p\ge2\), with \(F=f-\theta A\), and the
 restrictions of \(f,G\) to \(D\) admit extensions in
 \(C_b^2(\mathbb R^d;\mathbb R^d)\) and
 \(C_b^2(\mathbb R^d;\mathbb R^{d\times d_W})\), respectively.
\end{assumption}

For the exact solution, set \(\gamma_h=(\theta+\kappa)h\) and
define the one-step error
\begin{align}
 \mathcal R^{\mathrm M}_{n+1}
 ={}&Q_{\gamma_h}(X(t_{n+1}))-X(t_n)-\kappa hA(X(t_n))-hf(X(t_n))\notag\\
 &-G(X(t_n))\Delta W_n-\mathcal M_n(X(t_n)).
 \label{eq:milstein-defect-definition}
\end{align}

\begin{proposition}\label{lem:milstein-local}
 Under Assumption~\ref{ass:milstein-convergence}, the one-step error
 \eqref{eq:milstein-defect-definition} satisfies
 \begin{align}
  \|\mathbb E[\mathcal R^{\mathrm M}_{n+1}\mid\mathcal F_{t_n}]\|_{L^p}
  &\le Ch^2,\label{eq:milstein-local-mean}\\
  \|\mathcal R^{\mathrm M}_{n+1}\|_{L^p}
  +\|\mathcal R^{\mathrm M}_{n+1}
    -\mathbb E[\mathcal R^{\mathrm M}_{n+1}\mid\mathcal F_{t_n}]\|_{L^p}
  &\le Ch^{3/2},\label{eq:milstein-local-centered}
 \end{align}
 uniformly for \(0\le n<N\).
\end{proposition}
\begin{proof}
 The bounded derivatives of \(f,G\) imply that each \(H_{jk}=DG_kG_j\)
 is bounded and Lipschitz, and
 \(|\mathcal L_0f|+\sum_k|\mathcal L_0G_k|+|\mathcal L_1f|
 \le C(1+|F|)\), so \eqref{eq:barrier-moments} gives the required
 \(L^p\) bounds along the exact solution. For \(r=0,1\), put
 \(K_{n,r}(s)=(t_{n+1}-s)\mathcal L_r f(X(s))
 +[\kappa h+\theta(s-t_n)]\mathcal L_r A(X(s))\).
 Using these moment bounds, It\^o's formula and Fubini's theorem give
 \begin{align*}
  \mathcal R^{\mathrm M}_{n+1}
  ={}&\int_{t_n}^{t_{n+1}}K_{n,0}(s)\,ds
       +\int_{t_n}^{t_{n+1}}K_{n,1}(s)\,dW(s)\\
  &+\sum_{k=1}^{d_W}\int_{t_n}^{t_{n+1}}
        \int_{t_n}^{s}\mathcal L_0G_k(X(u))\,du\,dW_k(s)\\
  &+\sum_{j,k=1}^{d_W}\int_{t_n}^{t_{n+1}}\int_{t_n}^{s}
       \bigl(H_{jk}(X(u))-H_{jk}(X(t_n))\bigr)\,dW_j(u)\,dW_k(s).
 \end{align*}
 The moment bounds give
 \(\|K_{n,0}(s)\|_{L^p}+\|K_{n,1}(s)\|_{L^p}\le Ch\), while
 \eqref{eq:holder} and the Burkholder--Davis--Gundy inequality yield
 \begin{align*}
  &\left\|\int_{t_n}^{s}\mathcal L_0G_k(X(u))\,du\right\|_{L^p}
   +\sum_{j=1}^{d_W}\left\|\int_{t_n}^{s}
    \bigl(H_{jk}(X(u))-H_{jk}(X(t_n))\bigr)\,dW_j(u)\right\|_{L^p}\\
  &\qquad\le C(s-t_n)
       +C\left(\int_{t_n}^{s}(u-t_n)\,du\right)^{1/2}
       \le C(s-t_n),
 \end{align*}
 and applying the same inequality to the outer stochastic integrals gives
 \[
  \|\mathcal R^{\mathrm M}_{n+1}\|_{L^p}
  \le Ch^2+C\left(\int_{t_n}^{t_{n+1}}
          \bigl(h^2+(s-t_n)^2\bigr)\,ds\right)^{1/2}
  \le Ch^{3/2}.
 \]
 Since \(\int_{t_n}^{t_{n+1}}\|K_{n,0}(s)\|_{L^p}\,ds\le Ch^2\) and all
	stochastic terms have zero conditional mean, \eqref{eq:milstein-local-mean}
	follows, and conditional Jensen's inequality gives the centered bound.
\end{proof}

\begin{theorem}\label{thm:milstein-convergence}
 Under Assumption~\ref{ass:milstein-convergence}, the BBM scheme
 \eqref{eq:unified-milstein} has a unique value in \(D\) at every
 step. Moreover, there exists a constant \(C>0\), independent of
 \(h\) and \(N\), such that
 \begin{equation}\label{eq:milstein-rate}
  \mathbb E\max_{0\le n\le N}|X(t_n)-X_n|^p\le Ch^p.
 \end{equation}
 The same conclusion holds for the expression
 \eqref{eq:commutative-milstein} under \eqref{eq:commutative-noise}.
\end{theorem}
\begin{proof}
 The preservation statement follows from Proposition~\ref{prop:resolvent}.
 The iterated integrals are independent of \(\mathcal F_{t_n}\), with
 \(\mathbb E[I_{jk}^n\mid\mathcal F_{t_n}]=0\) and
 \(\mathbb E[|I_{jk}^n|^p\mid\mathcal F_{t_n}]\le C_ph^p\).
 With \(\alpha=\kappa/(\theta+\kappa)\in[0,1]\), the BBM version of
 \eqref{eq:Q-numerical-expansion} has weights \(\alpha^{n-1-j}\)
 and an additional centered sum
 \(\sum_{j=0}^{n-1}\alpha^{n-1-j}\mathcal M_j(X_j)\).
 Its \(L^p\) norm is at most \(C(nh^2)^{1/2}\), so the argument of
 Lemma~\ref{lem:numerical-barrier-moment} gives
 \(\sup_n\|Q_{\gamma_h}(X_n)\|_{L^p}\le C\).

 Use \(e_n,\widehat e_n\) from \eqref{eq:error-notation} with
 \(\gamma_h=(\theta+\kappa)h\), and put
 \(a_n=A(X(t_n))-A(X_n)\).
 Monotonicity gives \(|e_n|\le|e_n+\kappa h a_n|\le|\widehat e_n|\).
 The error recursion \eqref{eq:common-error-recursion} remains valid
 with \(I_{n,1}=e_n+\kappa h a_n+h(f(X(t_n))-f(X_n))\),
 \(I_{n,3}=\mathbb E[\mathcal R^{\mathrm M}_{n+1}\mid\mathcal F_{t_n}]\),
 and \(I_{n,2}=S_n+\mathcal R^{\mathrm M}_{n+1}-I_{n,3}\), where
 \[
 S_n=\bigl(G(X(t_n))-G(X_n)\bigr)\Delta W_n
       +\sum_{j,k=1}^{d_W}\bigl(H_{jk}(X(t_n))-H_{jk}(X_n)\bigr)I_{jk}^n.
 \]
 The Lipschitz bounds on \(f,G,H_{jk}\) give
 \begin{align*}
  |I_{n,1}|^2&\le(1+Ch)|\widehat e_n|^2,
  \qquad \mathbb E[S_n\mid\mathcal F_{t_n}]=0,\\
  \mathbb E[|S_n|^p\mid\mathcal F_{t_n}]
  &\le C(h^{p/2}+h^p)|e_n|^p
   \le Ch^{p/2}|\widehat e_n|^p,
 \end{align*}
 which are the same stability estimates as for BBE, while
 Proposition~\ref{lem:milstein-local} gives
 \begin{align*}
  \mathbb E\left(\sum_{n=0}^{N-1}
       |\mathcal R^{\mathrm M}_{n+1}-I_{n,3}|^2
       +h^{-1}\sum_{n=0}^{N-1}|I_{n,3}|^2\right)^{p/2}
  &\le C N^{p/2}\bigl(h^{3p/2}+h^{-p/2}h^{2p}\bigr)\\
  &\le Ch^p.
 \end{align*}
 Repeating the squared-error and discrete martingale estimates in
 Theorem~\ref{thm:strong-convergence}, followed by Gronwall's inequality,
 now yields
 \(\mathbb E\max_{n\le N}|e_n|^p
 \le\mathbb E\max_{n\le N}|\widehat e_n|^p\le Ch^p\).
 Under \eqref{eq:commutative-noise}, the two expressions for
 \(\mathcal M_n\) coincide.
\end{proof}
\begin{remark}\label{rem:decoupling}
	In the present schemes, the same barrier function $A$ appears in the
	implicit singular drift and in the balancing term. This is used in the
	stability estimate \eqref{eq:error-ordering}, whose second inequality follows from
	$\langle e_n+\kappa h^{1/2}a_n,\,a_n\rangle\ge 0$, and in the recursion
	in the proof of Lemma~\ref{lem:numerical-barrier-moment}. If a different barrier function $B$ is used in
	the balancing term, i.e., $Q_h=I+\theta hA+\kappa h^{1/2}B$, unique
	solvability and invariance of $D$ are preserved. The argument above,
	however, would require $\langle B(x)-B(y),A(x)-A(y)\rangle\ge 0$, which
	may fail in several dimensions, as well as moment bounds for $B$.
\end{remark}
\subsection{Convergence results for representative models}\label{subsec:model-convergence}
We apply Theorems~\ref{thm:strong-convergence} and
\ref{thm:milstein-convergence} to the representative models in
Section~\ref{subsec:representative-models}.

\begin{corollary}\label{cor:model-rates}\label{cor:ball-convergence}
	Let \(p\ge2\), and consider one of the following models:
	\begin{enumerate}
		\item[(i)] the polynomial equation \eqref{eq:polynomial-model} with
		\(q\in\{1,2\}\) and \(A(x)=\operatorname{arctanh}x\), or the SIS-type and
		Nagumo-type coefficients of Remark~\ref{rem:other-models} with
		\(A(x)=\log(x/(1-x))\), in both cases with \(\theta=0\) and \(\kappa>0\);
		\item[(ii)] the logarithmic-potential equation \eqref{eq:log-model} with
		\(\kappa\ge0\);
		\item[(iii)] the equation \eqref{eq:ball-model} on the unit ball with
		\(\kappa>0\);
		\item[(iv)] the coupled logarithmic-potential system
		\eqref{eq:coupled-log-model} with \(\kappa\ge0\).
	\end{enumerate}
	For every \(h>0\), the BBE and BBM schemes \eqref{eq:unified-euler} and
	\eqref{eq:unified-milstein} have unique values in \(D\) at every step, and
	their solutions \(X_n^{\mathrm E}\) and \(X_n^{\mathrm M}\) satisfy
	\begin{equation}\label{eq:model-rates}
		\mathbb E\max_{0\le n\le N}|X(t_n)-X_n^{\mathrm E}|^p\le Ch^{p/2},
		\qquad
		\mathbb E\max_{0\le n\le N}|X(t_n)-X_n^{\mathrm M}|^p\le Ch^p,
	\end{equation}
	where \(C\) depends on \(d\) in case~(iv).
\end{corollary}

\begin{proof}
	We have verified Assumptions~\ref{ass:invariance} and \ref{ass:moments}
	in Section~\ref{subsec:representative-models}. In all four cases, \(f\) and \(G\) are
	polynomials, hence bounded and Lipschitz on the bounded domain \(D\).
	Multiplying them by a smooth function equal to one on a neighborhood of
	\(\overline D\) and vanishing outside a ball, we obtain \(C_b^2\)
	extensions that coincide with \(f\) and \(G\) on \(D\). As a result,
	Assumptions~\ref{ass:euler-convergence} and~\ref{ass:milstein-convergence}
	hold, and the claims follow from Theorems~\ref{thm:strict-preservation},
	\ref{thm:strong-convergence}, and~\ref{thm:milstein-convergence}.
\end{proof}

In case~(iii), \(H_{12}(0)-H_{21}(0)=\sigma^2\eta e_1\ne0\) for
\(\sigma\eta\ne0\), so the noise is noncommutative and BBM uses the full
iterated integrals. In case~(iv), we have \(G_k=\sigma(1-x_k^2)e_k\), hence
\(H_{jk}=0\) for \(j\ne k\) and \(H_{kk}(x)=-2\sigma^2x_k(1-x_k^2)e_k\), so
\eqref{eq:commutative-noise} holds and \eqref{eq:commutative-milstein}
reduces to
\(
(\mathcal M_n(x))_i=-\sigma^2x_i(1-x_i^2)\bigl((\Delta W_{n,i})^2-h\bigr)
\).

\begin{proposition}\label{prop:square-root-convergence}
		Consider either the Cox--Ingersoll--Ross equation
	\[
		dX(t)=a\bigl(b-X(t)\bigr)\,dt
		+\sigma\sqrt{X(t)}\,dW(t),
		\qquad X(0)=x_0\in(0,\infty),
	\]
	where \(a,b,\sigma>0\), or the Wright--Fisher equation
	\[
		dX(t)=\bigl(\alpha-(\alpha+\beta)X(t)\bigr)\,dt
		+\sigma\sqrt{X(t)(1-X(t))}\,dW(t),
		\qquad X(0)=x_0\in(0,1),
	\]
	where \(\alpha,\beta,\sigma>0\). 	For the CIR equation, take \(A(x)=\log x\), and for the Wright--Fisher
	equation, take \(A(x)=\log\frac{x}{1-x}\). Let \(\kappa>0\),
	\(\gamma_h=\kappa h^{1/2}\), and define the BBE scheme by
	\(Q_{\gamma_h}(X_{n+1})=Q_{\gamma_h}(X_n)+hF(X_n)+G(X_n)\Delta W_n\),
	\(X_0=x_0\). Then the numerical solution is uniquely defined and
	satisfies \(X_n\in(0,\infty)\) for the CIR equation and \(X_n\in(0,1)\)
	for the Wright--Fisher equation, for every \(0\le n\le N\) and every step size \(h>0\). Moreover, for all sufficiently small \(h\),
	\begin{equation}\label{eq:square-root-log-rate}
		\mathbb E\max_{0\le n\le N}
		|X(t_n)-X_n|^2
		\le
		\frac{C}{\log(1/h)}.
	\end{equation}
	The result holds for all positive model parameters and does not require
	strict non-attainment of the boundary by the exact solution.
\end{proposition}
\begin{proof}
	As \(Q_\gamma\) is a strictly increasing bijection from the state space onto \(\mathbb R\), preservation follows as in Theorem~\ref{thm:strict-preservation}.
	The diffusion coefficient is only \(1/2\)-H\"older continuous,
	so the convergence estimate is proved by a Yamada--Watanabe
	argument in Appendix~\ref{app:square-root-proof}.
\end{proof}

\section{Numerical experiments}\label{sec:numerics}
\vspace{-2pt}

We illustrate Theorems~\ref{thm:strict-preservation},
\ref{thm:strong-convergence}, and~\ref{thm:milstein-convergence} and
Corollary~\ref{cor:milstein-preservation} on the models of
Section~\ref{subsec:representative-models} and on an SDE on the simplex,
compare costs on the coupled system, and discuss the choice of \(\kappa\)
for \(\theta>0\) on a scalar example.

In the boundary tests, BBE, BBM, and the explicit Euler--Maruyama (EM) and
Milstein schemes are run on the same \(100\) Brownian paths, and the explicit
schemes are stopped at their first exit; no BBE or BBM path leaves the
domain (Table~\ref{tab:preservation}). In the convergence tests, we use the
maximal strong error
\begin{equation}\label{eq:mc-max-error}
	\operatorname{err}(h)
	=
	\left(
	\frac1M\sum_{\ell=1}^M
	\max_{0\le n\le N}
	\bigl|X_n^{(\ell)}-X_{\mathrm{ref}}^{(\ell)}(t_n)\bigr|^2
	\right)^{1/2},
\end{equation}
where \(X_n^{(\ell)}\) and \(X_{\mathrm{ref}}^{(\ell)}\) are the numerical
and reference solutions on the \(\ell\)-th of \(M\) sample paths, and
\(h=2^{-4},\ldots,2^{-10}\) unless stated otherwise. Coarse Brownian
increments are sums of fine ones, and each implicit step is solved to
round-off accuracy, by a safeguarded Newton iteration unless an explicit
formula is available.
\begin{table}[htbp]
	\centering
	\setlength{\tabcolsep}{5pt}
	\caption{Number of the \(100\) boundary-test paths on which a computed
		value leaves the {domain \(D\)};
		Sections~\ref{subsec:scalar-experiments}--\ref{subsec:simplex-experiment}.}
	\label{tab:preservation}
	\begin{tabular}{llcccc}
		\toprule
		Model & \(D\) & BBE & BBM & EM & Milstein \\
		\midrule
		SIS & \((0,1)\) & 0/100 & 0/100 & 74/100 & 80/100 \\
		Logarithmic potential & \((-1,1)\) & 0/100 & 0/100 & 87/100 & 98/100 \\
		Allen--Cahn type & \(B_1(0)\subset\mathbb R^2\) & 0/100 & 0/100 & 100/100 & 99/100 \\
		Coupled logarithmic potential & \((-1,1)^{256}\) & 0/100 & 0/100 & 1/100 & 0/100 \\
		Coupled logarithmic potential & \((-1,1)^{4096}\) & 0/100 & 0/100 & 15/100 & 0/100 \\
		Simplex-valued & \(\Delta_3^\circ\) & 0/100 & 0/100 & 80/100 & 1/100 \\
		Simplex-valued & \(\Delta_4^\circ\) & 0/100 & 0/100 & 88/100 & 6/100 \\
		\bottomrule
	\end{tabular}
	\vspace{-4mm}
\end{table}

\subsection{Scalar examples}\label{subsec:scalar-experiments}

For the SIS coefficients \(F(x)=x(1-x)\) and \(G(x)=\lambda x(1-x)\) of
Remark~\ref{rem:other-models}, we take \(A(x)=\log(x/(1-x))\), \(\theta=0\),
and \(\kappa=0.1\), and for the logarithmic-potential
equation~\eqref{eq:log-model}, \(A(x)=\operatorname{arctanh}x\) and
\(\kappa=0\); strict preservation then comes from the numerical and the
physical barrier, respectively.

\begin{figure}[htbp]
\centering
\subfloat[SIS.\label{fig:sis-convergence}]{\includegraphics[width=0.32\textwidth]{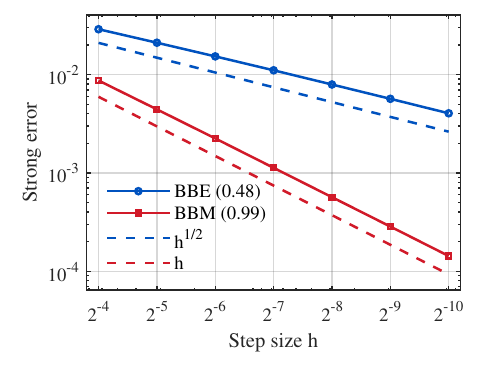}}\hfill
\subfloat[Logarithmic potential.\label{fig:log-convergence}]{\includegraphics[width=0.32\textwidth]{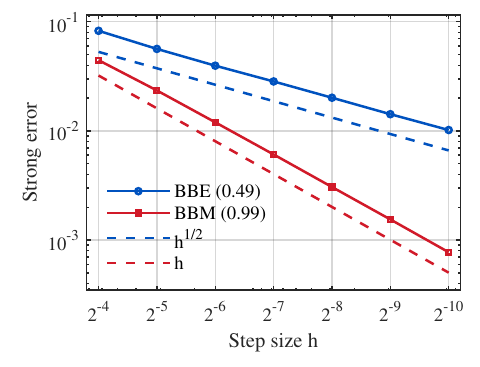}}\hfill
\subfloat[Unit ball.\label{fig:vector-ac-convergence}]{\includegraphics[width=0.32\textwidth]{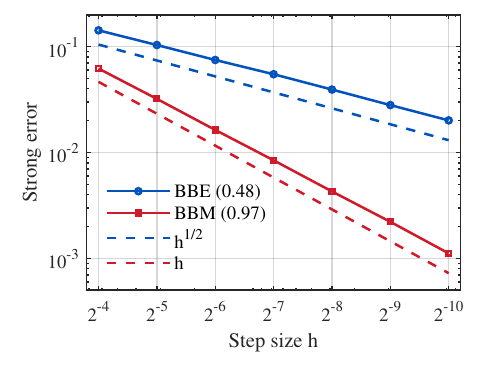}}
\caption{Maximal strong errors~\eqref{eq:mc-max-error} for the scalar
examples (Section~\ref{subsec:scalar-experiments}) and the unit ball
(Section~\ref{subsec:vector-ac-experiment}). The dashed lines have slopes \(1/2\) and \(1\).}
\label{fig:scalar-convergence}\label{fig:vector-ac-results}
\vspace{-4mm}
\end{figure}

The boundary tests use \(T=1\), \(h=1/8\), \(x_0=0.9\), \(\lambda=3\), and
\((\theta,\theta_c,\sigma)=(0.8,1.8,1.8)\). The convergence tests use \(T=1\),
\(x_0=0.3\), \(M=5000\), \(\lambda=0.75\), and
\((\theta,\theta_c,\sigma)=(1,1.5,0.7)\), with the Lamperti backward Euler
method~\cite{NeuenkirchSzpruch2014} at \(h_{\mathrm{ref}}=2^{-16}\) as
reference. In Figure~\ref{fig:scalar-convergence}, BBE and BBM
converge with orders \(1/2\) and \(1\) for both models, as stated in
Corollary~\ref{cor:model-rates}.

For \(\theta>0\), the coefficient \(\kappa\) is a free parameter: as
\(\gamma_h=(\theta+\kappa)h\), BBM with \(\kappa>0\) is BBM with \(\kappa=0\)
for the decomposition \(F=(f+\kappa A)-(\theta+\kappa)A\). As an
illustration, we consider on \(D=(-\pi/2,\pi/2)\)
\[
dX=-\bigl(\tan X+11\sin X\bigr)\,dt+\tfrac12\,dW,\qquad
\pi(x)\propto\cos^8x\,e^{88(\cos x-1)},
\]
where \(\pi\) is the stationary density, with \(\theta=1\) and
\(A(x)=\tan x+c\sin x\), \(c\ge0\); the assumptions of
Section~\ref{sec:exact} hold with \(p=2\). The linearization of BBM at
\(x=0\) reproduces the stationary variance of the linearized equation if and
only if \mbox{\((1+\kappa)(1+c)=6\)}, and is then the trapezoidal rule; for \(c=2\),
this gives \(\kappa=1\). For \(h=1/64\), this choice reduces the relative
error of the stationary second moment \(\int_Dx^2\pi(x)\,dx\) from \(4.9\%\)
to \(0.04\%\), and the strong error to that of the trapezoidal rule for the
drift, below that of drift-implicit Euler.
The choice \(c=5\), \(\kappa=0\) gives the same
variance-matching property for the linearized
equation; \(\kappa\) obtains it with \(A\) itself and keeps the
structure of the resolvent.

\subsection{The two-dimensional unit ball}\label{subsec:vector-ac-experiment}

We take \(d=d_W=2\), \(A(x)=x/(1-|x|^2)\), \(\theta=0\), and \(\kappa=0.02\)
in~\eqref{eq:ball-model}. For \(\sigma\eta\ne0\), the noise is noncommutative
(see the comment after Corollary~\ref{cor:ball-convergence}), so BBM and the
Milstein scheme use L\'evy areas, which we sample by Fourier inversion of
their conditional characteristic function~\cite{Levy1951,MalhamWiese2010}
and combine over coarser steps by Chen's relation~\cite{Chen1957}.
With this barrier, the step is radial: for \(Z_n\ne0\),
\(X_{n+1}=rZ_n/|Z_n|\), where \(r\) is the unique root in \([0,1)\) of
\(r^3-|Z_n|r^2-(1+\gamma_h)r+|Z_n|=0\), given explicitly by Cardano's
formula. Each step therefore costs \(O(d)\) operations without iteration in
any dimension, whereas other barriers, such
as logarithmic ones, require a scalar Newton iteration.

The boundary test uses \(\sigma=2\), \(\eta=1\),
\(K=\left(\begin{smallmatrix}0&8\\0&0\end{smallmatrix}\right)\),
\(x_0=(0.3,-0.2)^{\mathsf T}\), \(T=8\), and \(h=2^{-5}\). The convergence test uses \(\sigma=0.8\), \(\eta=0.5\),
\(K=\left(\begin{smallmatrix}0&2\\0&0\end{smallmatrix}\right)\), the same
\(x_0\), \(T=1\), and \(M=5000\), with BBM at \(h_{\mathrm{ref}}=2^{-16}\) as
reference. In Figure~\ref{fig:vector-ac-results}(c), the observed orders
are \(1/2\) and \(1\), as stated in
Corollary~\ref{cor:ball-convergence}.

\subsection{Computational cost for a coupled logarithmic-potential system}\label{subsec:high-dimensional-experiment}

The singular drift acts on the whole boundary of the cube, so we take
\(\kappa=0\), as allowed by Corollary~\ref{cor:model-rates}; \(\kappa>0\) is
needed for \(\theta=0\) (Section~\ref{subsec:vector-ac-experiment}), and its
use for \(\theta>0\) is discussed in Section~\ref{subsec:scalar-experiments}. We compare BBE and BBM
with the drift-implicit Euler scheme
\(X_{n+1}-hF(X_{n+1})=X_n+G(X_n)\Delta W_n\) for
\((\theta,\theta_c,\nu,\sigma)=(1,1.5,1,1.8)\), \(T=1\), and
\(x_{0,i}=0.3\cos(2\pi(i-1)/d)\). BBE and BBM evaluate the coupling at
\(X_n\), so that each step consists of \(d\) independent scalar equations
\(X_{n+1,i}+\theta h\operatorname{arctanh}X_{n+1,i}=z_{n,i}\), and BBM needs
no L\'evy areas. Each Newton
iteration of drift-implicit Euler requires a tridiagonal solve, which we
perform by the Thomas algorithm in \(O(d)\) operations. The projected
Euler--Maruyama scheme is not applicable, since a projection onto the closed
cube can place a component at \(\pm1\), where \(\operatorname{arctanh}\) is
infinite.

\begin{figure}[htbp]
\centering
\subfloat[Maximal strong error.\label{fig:highdim-error-cost}]{\includegraphics[width=0.41\textwidth]{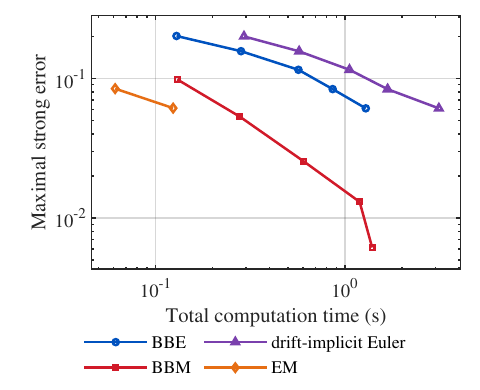}}\hfill
\subfloat[Time per step.\label{fig:vector-ac-highdim-cpu-time}]{\includegraphics[width=0.41\textwidth]{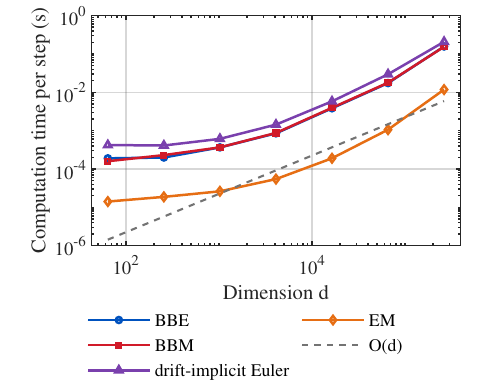}}
\caption{The coupled logarithmic-potential system
(Section~\ref{subsec:high-dimensional-experiment}). (a) Error against
total time for \(d=64\); EM is shown only on grids without exits. (b) Time
per step against \(d\); the dashed line is proportional to \(d\).}
\label{fig:vector-ac-highdim-cpu}
\vspace{-4mm}
\end{figure}

For the accuracy test, we take \(d=64\), \(M=200\),
\(h=2^{-5},\ldots,2^{-9}\), BBM at \(h_{\mathrm{ref}}=2^{-13}\) as reference,
and the error~\eqref{eq:mc-max-error} with \(|\cdot|\) replaced by
\(d^{-1/2}|\cdot|\). Timings are single-thread medians of five runs in MATLAB
R2024b, without the generation of the Brownian increments; the
boundary test in Table~\ref{tab:preservation} uses \(h=2^{-8}\). In
Figure~\ref{fig:vector-ac-highdim-cpu}(a), BBE and drift-implicit Euler
converge with order \(1/2\) and have almost equal errors, and BBM converges
with order \(1\) (fitted slopes \(0.45\) and \(1.03\)); drift-implicit Euler
takes longer than BBE, and BBM reaches a given accuracy at a lower cost than
both; EM leaves the cube for \(h\ge2^{-7}\). In Figure~\ref{fig:vector-ac-highdim-cpu}(b), BBM costs about
as much per step as BBE, drift-implicit Euler up to \(2.2\) times as much,
and EM about an order of magnitude less. For more general coupling graphs,
drift-implicit Euler requires a sparse factorization, whereas BBE and BBM still treat the coupling explicitly.

\subsection{A simplex-valued equation}\label{subsec:simplex-experiment}

Let \(m\ge2\), \(a\in\mathbb R^m\), \(\sigma\ge0\), and let
\(\Delta_m^\circ=\{x\in\mathbb R^m:x_i>0,\ \mathbf1^{\mathsf T}x=1\}\) be
the relatively open simplex. For an \(m\)-dimensional Brownian motion
\(W\), we consider
\begin{equation}\label{eq:simplex-model}
 dX(t)=F(X(t))\,dt+G(X(t))\,dW(t),\qquad X(0)=x_0\in\Delta_m^\circ,
\end{equation}
with
\begin{equation}\label{eq:simplex-coefficients}
 F_i(x)=x_i\bigl[a_i-a^{\mathsf T}x+\sigma^2(|x|^2-x_i)\bigr],
 \quad G(x)=\sigma\bigl(\operatorname{diag}(x)-xx^{\mathsf T}\bigr),
\end{equation}
whose exact solution is
\begin{equation}\label{eq:simplex-exact}
 X_i(t)=\frac{x_{0,i}\exp((a_i-\sigma^2/2)t+\sigma W_i(t))}
 {\displaystyle\sum_{j=1}^m
 x_{0,j}\exp((a_j-\sigma^2/2)t+\sigma W_j(t))}.
\end{equation}
We take \(\theta=0\), \(\kappa=10^{-3}\), and \(A(x)=-Pr(x)\), where
\(P=I_m-m^{-1}\mathbf1\mathbf1^{\mathsf T}\) and
\(r(x)=(x_1^{-1},\ldots,x_m^{-1})^{\mathsf T}\); that is, \(A\) is the
tangential gradient of \(x\mapsto-\sum_{i=1}^m\log x_i\). An isometric
affine parametrization of the hyperplane \(\mathbf1^{\mathsf T}x=1\)
identifies \(\Delta_m^\circ\) with a bounded open convex domain of
\(\mathbb R^{m-1}\), to which
Sections~\ref{sec:exact}--\ref{sec:convergence} apply; the implementation
keeps all \(m\) components, which stay on the hyperplane as
\(\mathbf1^{\mathsf T}A\), \(\mathbf1^{\mathsf T}F\),
\(\mathbf1^{\mathsf T}G\), and \(\mathbf1^{\mathsf T}\mathcal M_n\) vanish.
In these coordinates, \(A\) satisfies
\eqref{eq:barrier-geometry}, because
\(\langle x-y,A(x)-A(y)\rangle=\sum_i(x_i-y_i)^2/(x_iy_i)\ge0\) and
\(\max_ix_i^{-1}\le m+2|A(x)|\); moreover,
\(|\mathcal L_0A|+|\mathcal L_1A|\le C(1+|A|)\), so the assumptions of
Theorems~\ref{thm:strong-convergence} and~\ref{thm:milstein-convergence}
follow from Remark~\ref{rem:sufficient-condition} after a smooth cutoff of
the polynomial coefficients. The noise satisfies
\eqref{eq:commutative-noise}, and each resolvent step reduces to a scalar
monotone equation for a Lagrange multiplier.

\begin{figure}[htbp]
\centering
\subfloat[Path for \(m=3\).\label{fig:simplex-trajectories}]{\includegraphics[width=0.41\textwidth]{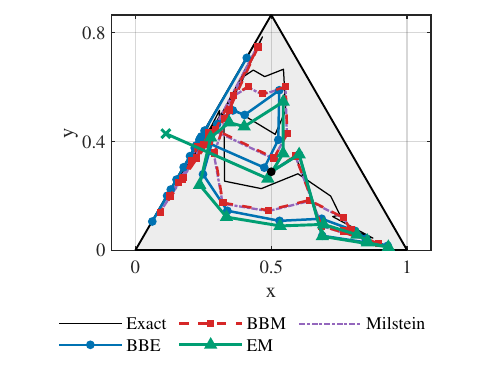}}\hfill
\subfloat[Maximal strong errors.\label{fig:simplex-rates}]{\includegraphics[width=0.41\textwidth]{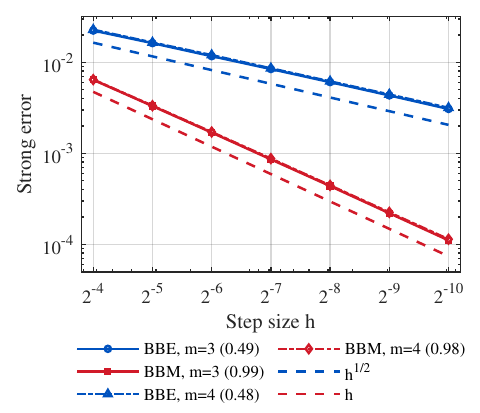}}
\caption{The simplex-valued equation (Section~\ref{subsec:simplex-experiment}). In (a), the path is
shown in Cartesian coordinates; the black dot marks the initial value and
the cross the first EM exit. In (b), the dashed lines have slopes \(1/2\)
and \(1\).}
\label{fig:simplex-results}
\vspace{-4mm}
\end{figure}

The boundary test uses \(T=2\), \(h=2^{-4}\), \(\sigma=2\),
\(a=(0.8,0.2,-0.4)^{\mathsf T}\) for \(m=3\),
\(a=(0.8,0.2,-0.4,-0.8)^{\mathsf T}\) for \(m=4\), and the barycenter as
initial value; Figure~\ref{fig:simplex-results}(a) shows a path on which
EM leaves the simplex for \(m=3\). The convergence test uses \(\sigma=0.7\), \(T=1\),
\(M=3000\), \(x_0=(0.45,0.35,0.20)^{\mathsf T}\) for \(m=3\), and
\(x_0=(0.40,0.30,0.20,0.10)^{\mathsf T}\) for \(m=4\), with the exact
solution~\eqref{eq:simplex-exact} as reference.
In Figure~\ref{fig:simplex-results}(b), BBE and BBM converge with
orders \(1/2\) and \(1\) for \(m=3\) and \(m=4\) (fitted slopes
\(0.48\)--\(0.49\) and \(0.98\)--\(0.99\)), in agreement with
Theorems~\ref{thm:strong-convergence} and~\ref{thm:milstein-convergence}.

\section{Conclusion}\label{sec:conclusion}
\vspace{-2pt}

We developed a barrier-balanced Euler scheme and its multidimensional
Milstein extension based on the decomposition $F=f-\theta A$ and the
resolvent $(I+\gamma_hA)^{-1}$. Both schemes strictly preserve the invariant
domain for every step size, and their maximal strong errors have orders
$1/2$ and $1$, respectively, for numerically introduced and physical
singular barriers alike. In the numerical experiments,
BBE and BBM kept every sample path inside the domain, and the observed
orders agreed with the theory; for the coupled logarithmic-potential
system, BBM reached a given accuracy at a lower cost than BBE and
drift-implicit Euler.

Several questions remain open. The choice of \(A\) affects the cost per
step: on the unit ball, the barrier \(x/(1-|x|^2)\) leads to a cubic
equation with an explicit root, whereas other barriers require an
iteration, and a systematic way to balance this
cost against the moment conditions of Section~\ref{sec:exact} is not
available. For a singular drift, the calibration of \(\kappa\) in
Section~\ref{subsec:scalar-experiments} relies on a linearization at an
equilibrium; a criterion for nonlinear or multidimensional problems remains
to be found. When the singular drift acts only on part of \(\partial D\), a
numerical barrier is still needed on the remaining part, which leads to
several barrier functions as in Remark~\ref{rem:decoupling}. Higher-order
schemes in several dimensions and SPDEs are left for future work.
\appendix

\section{Proof of Proposition~\ref{prop:coupled-log-moments}}
\vspace{-2pt}
\label{app:coupled-proof}
\begin{proof}
	Each component of \(A\) is strictly increasing in its own variable, so
	\(\langle x-y,A(x)-A(y)\rangle=\sum_i(x_i-y_i)(\operatorname{arctanh}x_i
	-\operatorname{arctanh}y_i)\ge0\), and
	\(\{x\in D:|A(x)|\le R\}\subset[-\tanh R,\tanh R]^d\); hence
	\eqref{eq:barrier-geometry} holds. The coefficients are locally Lipschitz
	on \(D\), and \(G\) is bounded. We write \(x=\tanh y\) componentwise. As
	\(|\tanh|\le1\) and each row of \(L\) has absolute row sum at most \(4\),
	we have \(|\theta_c\tanh y_i+\nu(L\tanh y)_i|\le c_0:=|\theta_c|+4|\nu|\),
	and
	\[
	\bigl(\mathcal L_0A(\tanh y)\bigr)_i
	=\bigl(\theta_c\tanh y_i+\nu(L\tanh y)_i-\theta y_i\bigr)\cosh^2y_i
	+\sigma^2\tanh y_i .
	\]
	As \(\mathcal L_1A=\sigma I_d\) and \(D^2V_p\) is diagonal, the left-hand
	side of \eqref{eq:lyap-generator} equals
	\[
	\sum_{i=1}^d\Bigl(v_p'(y_i)\bigl(\mathcal L_0A(\tanh y)\bigr)_i
	+\frac{\sigma^2}{2}v_p''(y_i)\Bigr).
	\]
	The ratios \(v_p'/v_p\) and \(v_p''/v_p\) are bounded, and \(v_p'(s)\)
	has the sign of \(s\). For \(|y_i|\ge2c_0/\theta\), we have
	\(\operatorname{sgn}(y_i)(\theta_c\tanh y_i+\nu(L\tanh y)_i-\theta y_i)
	\le c_0-\theta|y_i|\le0\), so the product of \(v_p'(y_i)\) with the first
	term of \((\mathcal L_0A)_i\) is nonpositive; for \(|y_i|<2c_0/\theta\),
	this product is bounded. For the remaining terms, we have
	\(|v_p'(y_i)\sigma^2\tanh y_i|+\frac{\sigma^2}{2}|v_p''(y_i)|\le Cv_p(y_i)\).
	Summing over \(i\) and using \(v_p\ge1\), we obtain \eqref{eq:lyap-generator}.
	Finally,
	\begin{gather*}
	|y|^p+|F(\tanh y)|^p\le C\Bigl(1+\sum_{i=1}^d|y_i|^p\Bigr),\\
	\bigl|(\mathcal L_0A(\tanh y))_i\bigr|^p\le C(1+|y_i|^p)\cosh^{2p}y_i\le Cv_p(y_i),
	\end{gather*}
	and, as \(\mathcal L_1A\) is constant, we obtain
	\eqref{eq:lyap-domination}. The constants depend on \(d\).
\end{proof}

\section{Proof of Proposition~\ref{prop:square-root-convergence}}
\vspace{-2pt}
\label{app:square-root-proof}
\begin{proof}
	
	As Assumption~\ref{ass:euler-convergence} is not applicable, we
	adapt the Yamada--Watanabe argument; cf.~\cite{GyongyRasonyi2011}.
		Let \(\Pi\) denote the metric projection onto the closed state space and put
	\(d_h=h^{1/2}+\gamma_h\log(1/\gamma_h)\).
	For \(0<\gamma<e^{-1}\), set
	\(\delta_\gamma=2\gamma\log(1/\gamma)\). For both barriers,
	\(Q_\gamma(\delta_\gamma)\ge0\), while for Wright--Fisher also
	\(Q_\gamma(1-\delta_\gamma)\le1\). As
		\(0<(Q_\gamma^{-1})'\le1\), monotonicity gives
	\(|Q_{\gamma_h}^{-1}(y)-\Pi(y)|\le C d_h(1+|y|)\) for \(y\in\mathbb R\)
	for CIR, whereas for Wright--Fisher the factor \(1+|y|\) can be omitted.
	Moreover,
	$
	|Q_{\gamma_h}^{-1}(y)|\le C+|y|.
	$
	Introduce
	\[
	Y_h(t)=Q_{\gamma_h}(x_0)
	+\int_0^tF(\bar X_h(s))\,\mathrm ds
	+\int_0^tG(\bar X_h(s))\,\mathrm dW(s),
	\]
	where \(\bar X_h(s)=X_n\) for \(t_n\le s<t_{n+1}\).
	Then \(Y_h(t_n)=Q_{\gamma_h}(X_n)\). The linear-growth bound and the BDG and Gronwall
	inequalities yield, for every \(p\ge2\),
	\[
	\mathbb E\sup_{0\le t\le T}|Y_h(t)|^p
	+\mathbb E\max_{0\le n\le N}|X_n|^p\le C_p,
	\qquad
	\|Y_h(s)-Y_h(t_n)\|_{L^p}\le C_p h^{1/2}.
	\]
	As a result, for
	$
	D_h(s):=
	\bigl|Q_{\gamma_h}^{-1}(Y_h(t_n))-\Pi(Y_h(s))\bigr|,
	$
	we have
	$
	\sup_{0\le s<T}\|D_h(s)\|_{L^p}\le C_p d_h.
	$
	
	Set \(e(t)=X(t)-Y_h(t)\). As \(\Pi(X(t))=X(t)\),
		the nonexpansiveness of \(\Pi\) gives
	\(|X(s)-\bar X_h(s)|\le |e(s)|+D_h(s)\).
	Furthermore,
	\[
	e(t)=e(0)+\int_0^t F(X(s))-F(\bar X_h(s))\,\mathrm ds
	+\int_0^t G(X(s))-G(\bar X_h(s))\,\mathrm dW(s),
	\]
	and \(|e(0)|=|\gamma_hA(x_0)|\le Cd_h\).
	Because \(F\) is Lipschitz and, for both square-root diffusions,
	$
	|G(x)-G(y)|^2\le C|x-y|,
	$
	we obtain
	\begin{align*}
	|F(X(s))-F(\bar X_h(s))|&\le C\bigl(|e(s)|+D_h(s)\bigr),\\
	|G(X(s))-G(\bar X_h(s))|^2&\le C\bigl(|e(s)|+D_h(s)\bigr).
	\end{align*}
	We now use the standard Yamada--Watanabe smooth approximation of the
		absolute value. Write \(\varepsilon=d_h\), and choose
	\(r=\varepsilon^{1/2}\), \(R=\varepsilon^{1/4}\), and
	\(L=\log(R/r)=\frac14\log(1/\varepsilon)\).
	There exists \(\phi\in C^2(\mathbb R)\) such that
	\[
	|z|-R\le\phi(z)\le|z|,\qquad |\phi'(z)|\le1,
	\qquad
	0\le\phi''(z)
	\le\frac{2\,\mathbf 1_{\{r<|z|<R\}}}{L|z|}.
	\]
	Applying It\^o's formula to \(\phi(e(t))\), using the preceding bounds
	and \(\|D_h(s)\|_{L^1}\le C\varepsilon\), gives
	\[
	\mathbb E|e(t)|
	\le C\left(
	R+\varepsilon+\frac1L+\frac{\varepsilon}{rL}
	\right)
	+C\int_0^t\mathbb E|e(s)|\,\mathrm ds,
	\]
		and thus, by Gronwall's inequality,
	\(\sup_{0\le t\le T}\mathbb E|e(t)|\le C/\log(1/d_h)\).
	Finally, let
	$
	H(t)=\mathbb E\sup_{0\le u\le t}|e(u)|^2.
	$
	Using the error equation, the Cauchy--Schwarz inequality for the drift term, and Doob's
	inequality for the stochastic integral, we obtain
	\[
	H(t)
	\le Cd_h^2+C\int_0^tH(s)\,\mathrm ds
	+C\int_0^t\mathbb E D_h(s)^2\,\mathrm ds
	+C\int_0^t\bigl(\mathbb E|e(s)|+\mathbb E D_h(s)\bigr)\,\mathrm ds.
	\]
	The preceding estimates and another application of Gronwall's inequality
		therefore imply
	\(\mathbb E\sup_{0\le t\le T}|e(t)|^2\le C/\log(1/d_h)\).
	At the grid points,
	\(|X(t_n)-X_n|\le |X(t_n)-Y_h(t_n)|
	+|\Pi(Y_h(t_n))-Q_{\gamma_h}^{-1}(Y_h(t_n))|\).
	The resolvent--projection estimate and the uniform moments of \(Y_h\)
		then yield
	\(\mathbb E\max_{0\le n\le N}|X(t_n)-X_n|^2\le C/\log(1/d_h)\), and, since
	\(\gamma_h=\kappa h^{1/2}\), we have \(d_h=O(h^{1/2}\log(1/h))\) and
	\(\log(1/d_h)\ge c\log(1/h)\) for all sufficiently small \(h\). This proves
	\eqref{eq:square-root-log-rate}.
\end{proof}

\end{document}